\documentclass[11pt]{article}

\usepackage[a4paper,margin=25mm]{geometry}
\usepackage{amsmath,amssymb,amsthm}
\usepackage{bm}
\usepackage{graphicx}
\usepackage{xcolor}
\usepackage[section]{placeins} 
\usepackage{float} 
\usepackage{authblk}
\usepackage{adjustbox} 
\usepackage{tikz}
\usetikzlibrary{positioning,arrows.meta,calc}
\usepackage[noabbrev]{cleveref} 

\newtheorem{lemma}{Lemma}[section]
\numberwithin{equation}{section}
\newtheorem{proposition}[lemma]{Proposition}
\newtheorem{theorem}[lemma]{Theorem}
\newtheorem{corollary}[lemma]{Corollary}
\theoremstyle{definition}
\newtheorem{definition}[lemma]{Definition}
\newtheorem{assumption}[lemma]{Assumption}
\newtheorem{rmk}[lemma]{Remark}
\newtheorem{example}[lemma]{Example}
\crefname{assumption}{Assumption}{Assumptions}
\crefname{rmk}{Remark}{Remarks}
\crefname{appendix}{Section}{Sections} 

\newcommand{\R}{\mathbb{R}}
\newcommand{\C}{\mathbb{C}}
\newcommand{\N}{\mathbb{N}}

\newcommand{\Span}{\operatorname{span}}

\title{Finite-Data Exactness of JetEDMD}
\author{Taiki YAMADA\textsuperscript{1}, Masahiro IKEDA\textsuperscript{2,4}, Isao ISHIKAWA\textsuperscript{3,4}}
\affil{\textsuperscript{1}The University of Tokyo, \textsuperscript{2}The University of Osaka, \textsuperscript{3}Kyoto University, \textsuperscript{4}RIKEN}
\date{December 2026}

\begin{document}

\maketitle

\begin{abstract}
Data-driven estimation of the Koopman operator is usually justified in the limit of infinitely many data.
From finitely many data, Extended Dynamic Mode Decomposition (EDMD) recovers the matrix representing the operator on a finite-dimensional space of observables exactly if this space is invariant, a condition rarely satisfied by nonlinear systems.
We prove that Jet Extended Dynamic Mode Decomposition (JetEDMD), a generalization of EDMD based on jets in a reproducing kernel Hilbert space, is exact under a weaker condition: the Koopman generator only needs to map the space into a larger finite-dimensional one.
For suitable kernels, including the Gaussian and exponential kernels, every polynomial vector field with an equilibrium satisfies this condition, and finitely many samples in general position suffice for exact estimation.
This class contains genuinely nonlinear systems, such as multistable systems and systems with a limit cycle.
The estimated matrix then provides the exact Taylor coefficients of analytic Koopman eigenfunctions at the equilibrium up to a finite order.
Combining these local coefficients with Pad\'e approximation, we recover limit cycles as singularities of the eigenfunctions, exactly for the Hopf normal form and approximately for the van der Pol oscillator.
\end{abstract}

\noindent\textbf{Keywords:} Koopman operator, extended dynamic mode decomposition, reproducing kernel Hilbert space, finite-data exactness, polynomial vector field, Pad\'e approximation

\section{Introduction}

Mathematical models play a central role in understanding phenomena across a wide range of scientific and engineering disciplines.
The theory of dynamical systems \cite{strogatz2018nonlinear} has been developed as the mathematical language for describing states that evolve in time.
Whether a dynamical system is linear or nonlinear is a fundamental distinction, since it largely determines how tractable the system is to analyze \cite{hirsch1974differential}.
If the system is linear, its long-term behavior can be read off exactly from the eigenvalues and eigenvectors of the matrix that defines it.
For nonlinear dynamical systems, in contrast, general methods for global analysis are still under development.

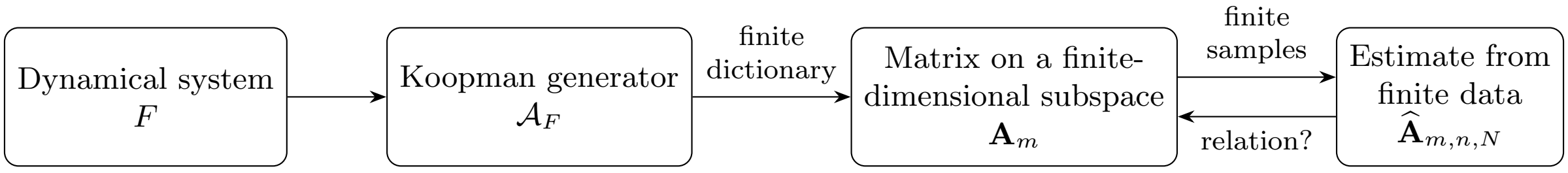
\begin{figure}[t]
    \centering
    \begin{tikzpicture}[
        box/.style={draw, rounded corners, align=center, minimum height=14mm, font=\footnotesize},
        lab/.style={font=\scriptsize, align=center},
        >={Stealth}]
        \node[box] (F) {Dynamical system\\ $F$};
        \node[box, right=10mm of F] (A) {Koopman generator\\ $\mathcal{A}_F$};
        \node[box, right=16mm of A] (Am) {Matrix on a finite-\\ dimensional subspace\\ $\mathbf{A}_m$};
        \node[box, right=16mm of Am] (Ah) {Estimate from\\ finite data\\ $\widehat{\mathbf{A}}_{m,n,N}$};
        \draw[->] (F) -- (A);
        \draw[->] (A) -- node[lab, above] {finite\\ dictionary} (Am);
        \draw[->] ([yshift=2mm]Am.east) -- node[lab, above] {finite\\ samples} ([yshift=2mm]Ah.west);
        \draw[->] ([yshift=-2mm]Ah.west) -- node[lab, below] {relation?} ([yshift=-2mm]Am.east);
    \end{tikzpicture}
    \caption{Two kinds of finiteness in the data-driven estimation of the Koopman operator.
    The finite dictionary restricts the infinite-dimensional operator to a matrix, and the finite number of samples introduces the approximation error in estimating this matrix.}
    \label{fig:finiteness}
\end{figure}

Koopman operator analysis \cite{koopman1931hamiltonian, budisic2012applied, mauroy2020koopman, brunton2022modern} is one such approach.
Instead of the dynamics of the state itself, the Koopman operator considers the evolution of functions that assign a measured quantity to each state of the system, which are called \emph{observables}.
It is linear even when the dynamics is nonlinear.
Since the space of observables is infinite-dimensional, the difficulty posed by nonlinearity is traded for that of infinite dimensionality.
An infinite-dimensional operator cannot be handled directly on a computer, and the standard approach is therefore to restrict attention to a finite-dimensional subspace of observables and to represent the action of the operator there by a matrix \cite{williams2015data}.
Such a subspace is specified by a finite set of observables that spans it.
This finite set is called a \emph{dictionary}.
In practice, the matrix is unknown and has to be estimated from samples of the dynamics.
Two kinds of finiteness are thus involved: the dictionary is finite, and so is the number of samples (\Cref{fig:finiteness}).
Throughout this paper, we use the term approximation only for the error caused by the finite number of samples, and not for the restriction to a finite dictionary.
That is, the approximation error is the deviation of the matrix estimated from finitely many samples from the matrix to be estimated, and we call the estimate exact when this error vanishes.

A central issue in the restriction to a finite-dimensional subspace is that the Koopman operator generally does not map the subspace into itself \cite{brunton2016koopman}.\footnote{An analogous issue arises already at the level of infinite-dimensional function spaces, where one must ask whether the Koopman operator maps the chosen space into itself, i.e., whether it is well defined and bounded on that space.
For instance, on reproducing kernel Hilbert spaces associated with analytic positive definite kernels, such as the Gaussian kernel, composition operators are bounded only when the underlying map is affine~\cite{ikeda2022boundedness}.
Boundedness in the infinite-dimensional setting thus plays the role that invariance plays for exactness in the finite-dimensional setting considered in this paper.}
Applying the operator to the functions in the subspace typically produces functions that lie partly outside it.
To obtain a matrix, one has to project these functions back onto the subspace, and the component outside it is lost.
This is known as the closure problem~\cite{kaiser2021datadriven}.
This loss is avoided only when the subspace is invariant under the Koopman operator, that is, when the operator maps the subspace into itself.

The closure problem also affects the approximation of the matrix from finite data.
A representative method is extended dynamic mode decomposition (EDMD)~\cite{williams2015data}, which estimates the matrix from samples of the dynamics for an explicitly chosen dictionary.
What we want to understand is the relation between the matrix to be estimated and its estimate.
One such relation is asymptotic consistency, established in many previous studies, in which the estimate converges as the number of samples tends to infinity~\cite{korda2018convergence}.
However, asymptotic consistency alone does not tell us whether the estimate is exact for a given finite number of samples.
In this paper, we keep both the dictionary and the number of samples finite in our theoretical arguments, and focus on exactness.
Exactness is valuable because quantities extracted from an exact matrix, such as eigenvalues or local expansions, carry no approximation error and can serve as reliable building blocks for further analysis \cite{korda2018linear}.
If the subspace is invariant, EDMD is exact as soon as sufficiently many (but finite) samples in general position are available \cite{haseli2023generalizing}.
Otherwise, the component outside the subspace remains as a residual, and the estimate is in general not exact for any finite number of samples.
This raises the following question: for which dynamical systems is the estimate exact with a finite dictionary and finitely many samples?

If we rely on invariance to obtain exactness, the known answers are restrictive.
For the dictionary of all monomials up to a given degree, the subspace is invariant when the vector field is affine (see \Cref{rmk:classical}).
Moreover, invariance cannot be recovered by enlarging the dictionary.
Indeed, if the span of the dictionary is invariant under the Koopman operator, then the dictionary cannot distinguish the $\omega$-limit sets of the system~\cite[Theorem~1]{liu2025properties}.
In other words, genuinely nonlinear behavior, such as multistability or a limit cycle surrounding an unstable equilibrium, is out of reach of this approach.
Thus, exactness through invariance is available precisely where lifting is least needed.

JetEDMD~\cite{ishikawa2025koopman}, which can be viewed as a generalization of EDMD, offers a promising direction.
In the original work on JetEDMD \cite{ishikawa2025koopman}, its asymptotic consistency was established, and numerical experiments, necessarily performed with finitely many samples, showed remarkably high accuracy compared with EDMD.
However, the reason for this accuracy in the finite-sample regime has remained unexplained.

In this paper, we show that JetEDMD possesses a regime in which it is exact (\Cref{thm:exactness}), and that the condition defining this regime is a relaxation of the invariance condition required for EDMD (\Cref{eq:inclusion}).
The Koopman operator need not map the chosen subspace into itself, and it suffices that it maps the subspace into a larger finite-dimensional one.
As a consequence, for suitable kernels such as the Gaussian and exponential kernels, JetEDMD is exact for every polynomial vector field with an equilibrium point (\Cref{cor:polynomial}).
This class includes systems with multiple $\omega$-limit sets, such as multistable systems and systems with a limit cycle surrounding an unstable equilibrium, which are out of reach as long as invariance is required, as in the case of EDMD.
For these systems, the exact matrix does not provide a global linear representation of the dynamics, but it provides the exact Taylor coefficients of the Koopman eigenfunctions at the equilibrium up to a finite order.
We also demonstrate that, when the eigenfunctions are analytic, the eigenfunctions can be extended from these coefficients beyond a neighborhood of the equilibrium by analytic continuation, which reveals global structures such as a limit cycle (\Cref{sec:application}).

The remainder of this paper is organized as follows.
\Cref{sec:jetedmd} introduces the setting of dynamical systems and JetEDMD and shows that EDMD is recovered as a special case.
\Cref{sec:exact} presents our main result, which identifies the exact regime of JetEDMD, and gives its proof.
\Cref{sec:application} demonstrates an application of this exactness: using Pad\'e approximation, we recover, exactly or approximately, eigenfunctions that are singular on a limit cycle from finitely many data, whereas EDMD fails to do so from the same data.
\Cref{sec:discussion} discusses the implications of our results and future directions, and \Cref{sec:conclusion} concludes the paper.

\section{Dynamical Systems and JetEDMD}\label{sec:jetedmd}

\subsection{Dynamical systems and the Koopman generator}\label{subsec:koopman}

For simplicity of explanation, we consider continuous-time dynamical systems.
Let the state space be $\R^{d}$, where $d$ denotes its dimension, and denote its element by $x \in \R^{d}$.
A continuous-time dynamical system on the state space $\R^{d}$ is given by a vector field $F\colon \R^{d} \to \R^{d}$ through the differential equation
\begin{equation}
    \dot{x}_t = F(x_t), \qquad x_0 \in \R^{d},
    \label{eq:ode}
\end{equation}
where the subscript denotes time, i.e., $x_t \in \R^{d}$ is the state at time $t \geq 0$.

If $F$ is linear, i.e., $F(x) = Ax$ for some $A \in \R^{d \times d}$, the solution of \eqref{eq:ode} is obtained analytically as
\begin{equation}
    x_t = e^{tA} x_0.
    \label{eq:linear_solution}
\end{equation}
Moreover, if $A$ is diagonalizable as $A = V \Lambda V^{-1}$ with $\Lambda = \operatorname{diag}(\lambda_1, \dots, \lambda_{d})$, then $e^{tA} = V e^{t\Lambda} V^{-1}$, and $e^{t\Lambda} = \operatorname{diag}(e^{t\lambda_1}, \dots, e^{t\lambda_{d}})$.
Thus, the behavior of a linear system is completely determined by the eigenvalue decomposition of $A$.

In general, however, $F$ is nonlinear, and no such closed-form description is available.
In the Koopman operator framework, one instead considers a linear operator acting on the space $C^\infty(\R^{d})$ of smooth observables, i.e., smooth real-valued functions on $\R^{d}$.
\begin{assumption}\label{as:smooth}
The vector field $F$ is smooth.
\end{assumption}
Under \Cref{as:smooth}, the Koopman generator \cite{lasota1994chaos} associated with $F$ is the linear operator
\begin{equation}
    \mathcal{A}_F\colon C^\infty(\R^{d}) \to C^\infty(\R^{d}), \qquad \mathcal{A}_F\, g := \sum_{i=1}^{d} F_i \frac{\partial g}{\partial x_i},
    \label{eq:koopman_generator}
\end{equation}
where $F_i$ denotes the $i$-th component of $F$.

\subsection{JetEDMD}\label{subsec:jetedmd}

We now introduce the setting specific to JetEDMD.
Let $k\colon \R^{d} \times \R^{d} \to \R$ be a smooth real-valued positive definite kernel on $\R^{d}$.
The positive definite kernel $k$ corresponds to a real reproducing kernel Hilbert space (RKHS) $H_k$, whose inner product is denoted by $\langle \cdot, \cdot \rangle_{H_k}$ \cite{aronszajn1950theory}.
The smoothness of $k$ ensures that $H_k$ is continuously embedded in $C^\infty(\R^{d})$ \cite{steinwart2008support}.
The elements of $H_k$ are more suitable for calculation than general elements of $C^\infty(\R^{d})$ due to the reproducing property \cite{steinwart2008support}
\begin{equation}
    k(x, \cdot) \in H_k \quad \text{and} \quad g(x) = \langle g, k(x, \cdot) \rangle_{H_k} \qquad \forall x \in \R^{d},\ \forall g \in H_k.
    \label{eq:reproducing}
\end{equation}
However, $H_k$ is still infinite-dimensional in general.
To obtain a finite-dimensional representation of $\mathcal{A}_F$, we restrict our attention to finite-dimensional subspaces of $H_k$.
In JetEDMD, we impose the following assumption.
\begin{assumption}\label{as:equilibrium}
The vector field $F$ has at least one equilibrium point, i.e., there exists $x \in \R^{d}$ such that $F(x) = 0$.
\end{assumption}
We fix one such point as $p \in \R^{d}$, so that $F(p) = 0$.
For a multi-index $\alpha = (\alpha_1, \dots, \alpha_{d}) \in \N^{d}$, where $\N$ includes $0$, we define
\begin{equation}
    v_{p,\alpha} := \partial_x^\alpha k(x, \cdot)\big|_{x = p}, \qquad \partial_x^\alpha := \frac{\partial^{|\alpha|}}{\partial x_1^{\alpha_1} \cdots \partial x_{d}^{\alpha_{d}}}, \qquad |\alpha| := \sum_{i=1}^{d} \alpha_i,
    \label{eq:jet_dictionary}
\end{equation}
where the derivative is taken with respect to the first argument of $k$.
The reproducing property \eqref{eq:reproducing} extends to derivatives \cite{steinwart2008support}:
\begin{equation}
    v_{p,\alpha} \in H_k \quad \text{and} \quad \partial^\alpha g(p) = \langle g, v_{p,\alpha} \rangle_{H_k} \qquad \forall \alpha \in \N^{d},\ \forall g \in H_k.
    \label{eq:derivative_reproducing}
\end{equation}
For $m \in \N$, we define the finite-dimensional subspace $V_m \subset H_k$ by
\begin{equation}
    V_m := \Span\{ v_{p,\alpha} \mid \alpha \in \N^{d},\ |\alpha| \leq m \}.
    \label{eq:Vm}
\end{equation}
Let $r_m := \dim V_m$.
We fix an orthonormal system $\{v_i\}_{i=1}^{\infty}$ in $H_k$ such that $\{v_i\}_{i=1}^{r_m}$ is an orthonormal basis of $V_m$ for every $m \in \N$.
Let $\pi_m\colon H_k \to V_m$ denote the orthogonal projection onto $V_m$, where orthogonality is with respect to the inner product $\langle \cdot, \cdot \rangle_{H_k}$.
\begin{assumption}[Domain condition]\label{as:domain}
$\mathcal{A}_F V_m \subset H_k$.
\end{assumption}
\Cref{as:domain} is required to define the target of estimation, the linear operator $\pi_m \mathcal{A}_F|_{V_m}$ on the finite-dimensional subspace $V_m$.
We denote by $\mathbf{A}_m \in \R^{r_m \times r_m}$ the representation matrix of $\pi_m \mathcal{A}_F|_{V_m}$ on $V_m$ with respect to the orthonormal basis $\{v_i\}_{i=1}^{r_m}$, i.e.,
\begin{equation}
    (\mathbf{A}_m)_{ij} := \langle \pi_m \mathcal{A}_F v_j, v_i \rangle_{H_k}, \qquad i, j = 1, \dots, r_m.
    \label{eq:AF_entries}
\end{equation}
Since $\pi_m$ is self-adjoint as an operator on $H_k$ and $\pi_m v_i = v_i$ for $i \leq r_m$, these entries can also be written without the projection:
\begin{equation}
    (\mathbf{A}_m)_{ij} = \langle \mathcal{A}_F v_j, v_i \rangle_{H_k}, \qquad i, j = 1, \dots, r_m.
    \label{eq:AF_entries_simple}
\end{equation}

\begin{rmk}[Role of the equilibrium point]\label{rmk:equilibrium}
\Cref{as:equilibrium} concerns the first of the two kinds of finiteness in \Cref{fig:finiteness}, namely the restriction to a finite dictionary, through the interpretation of $\mathbf{A}_m$.
If $F(p) = 0$ and $\mathcal{A}_F$ is densely defined on $H_k$, the adjoint $\mathcal{A}_F^*$ maps $V_m$ into itself~\cite[Theorem~5.4]{ishikawa2025koopman}, and by \eqref{eq:AF_entries_simple} the matrix $\mathbf{A}_m$ is the transpose of the representation matrix of the restriction $\mathcal{A}_F^*|_{V_m}$ with respect to $\{v_i\}_{i=1}^{r_m}$.
The subject of this paper is the second kind, the error caused by the finite number of samples in estimating $\mathbf{A}_m$.
How $\mathbf{A}_m$ is related to the generator is therefore outside the scope of this paper, and the exactness in \Cref{thm:exactness} holds without this assumption.
\end{rmk}

We now construct an estimator of $\mathbf{A}_m$ from data.
To this end, we consider the setting in which $N$ pairs of data points $\{(x^{(\ell)}, y^{(\ell)})\}_{\ell=1}^{N} \subset \R^{d} \times \R^{d}$ are given, where $y^{(\ell)} = F(x^{(\ell)})$ is the velocity at $x^{(\ell)}$.
Throughout, the superscript $(\ell)$ indexes data points, distinguishing it from the subscript $t$ for time and the indices $i, j$ for the basis.
For $n \in \N$, we define the matrices $\bm{\Psi}_{n,N}, \bm{\Psi}'_{n,N} \in \R^{r_n \times N}$ by
\begin{align}
    (\bm{\Psi}_{n,N})_{i\ell} &:= v_i(x^{(\ell)}),
    \label{eq:Psi}\\
    (\bm{\Psi}'_{n,N})_{i\ell} &:= (\mathcal{A}_F v_i)(x^{(\ell)}),
    \label{eq:Psi_prime}
\end{align}
for $i = 1, \dots, r_n$ and $\ell = 1, \dots, N$.\footnote{The matrix $\bm{\Psi}_{n,N}$ is obtained simply by evaluating the basis functions $v_i$ at the data points.
By \eqref{eq:reproducing}, $v_i(x^{(\ell)}) = \langle v_i, k(x^{(\ell)}, \cdot) \rangle_{H_k}$, so the $\ell$-th column of $\bm{\Psi}_{n,N}$ consists of the coordinates of $\pi_n k(x^{(\ell)}, \cdot)$ with respect to $\{v_i\}_{i=1}^{r_n}$.
For $\bm{\Psi}'_{n,N}$, note that, by \eqref{eq:koopman_generator}, $\mathcal{A}_F v_i$ is a linear combination of the first-order derivatives of $v_i$ with coefficients given by the components of $F$, whose values at the data points are $y^{(\ell)}$.
Since each $v_i$ is a linear combination of $\{v_{p,\alpha}\}_{|\alpha| \leq n}$, its derivatives are determined by those of $v_{p,\alpha}$, which are in turn given by partial derivatives of the known kernel $k$.
Hence $\bm{\Psi}'_{n,N}$ is also computable from the data.}
Using $\bm{\Psi}_{n,N}$, we define the Gram matrix $\mathbf{G}_{n,N} \in \R^{N \times N}$ by
\begin{equation}
    \mathbf{G}_{n,N} := \bm{\Psi}_{n,N}^\top \bm{\Psi}_{n,N}.
    \label{eq:gram}
\end{equation}
We are now ready to define the estimator $\widehat{\mathbf{A}}_{m,n,N} \in \R^{r_m \times r_m}$ of $\mathbf{A}_m$ by
\begin{equation}
    \widehat{\mathbf{A}}_{m,n,N} := \bm{\Psi}_{m,N}\, \mathbf{G}_{n,N}^{+}\, \bm{\Psi}'^{\top}_{m,N},
    \label{eq:estimator}
\end{equation}
where $^{\top}$ denotes the transpose and $^{+}$ the Moore--Penrose pseudo-inverse.
We call $\widehat{\mathbf{A}}_{m,n,N}$ the JetEDMD estimator.
It is computable from data alone and is determined by three parameters: $m$, which fixes the dimension $r_m$ of the target $\mathbf{A}_m$; $n$, which specifies the space $V_n$ in which the Gram matrix is computed; and the number of samples $N$.

\subsection{EDMD as a special case}\label{subsec:edmd}

The case $n = m$ recovers EDMD with the dictionary $\{v_i\}_{i=1}^{r_m}$~\cite{ishikawa2025koopman}.
In this case, the classical exactness of EDMD reads as follows.
\begin{proposition}[Classical exactness of EDMD]\label{prop:classical}
Suppose that $V_m$ is invariant under the generator, i.e.,
\begin{equation}
    \mathcal{A}_F V_m \subset V_m,
    \label{eq:invariance}
\end{equation}
and that $r_m \leq N$ with the data points in general position.
Then $\widehat{\mathbf{A}}_{m,m,N} = \mathbf{A}_m$.
\end{proposition}
This fact is well known for EDMD in the case of the Koopman operator of discrete-time systems; see, e.g., \cite[Sections~2.3 and 4]{haseli2023generalizing}.
The same argument applies to the version of EDMD for the generator~\cite{klus2020datadriven}.
In our setting, \Cref{prop:classical} is the special case $n = m$ of \Cref{thm:exactness}, which is proved in \Cref{sec:exact}.
As discussed in the introduction, the invariance \eqref{eq:invariance} for the space of all polynomials up to a given degree forces the vector field to be affine (see \Cref{rmk:classical}).

\section{Exact Regime of JetEDMD}\label{sec:exact}

\subsection{Asymptotic results in the previous work}\label{subsec:asymptotic}

In the previous work~\cite{ishikawa2025koopman}, the following asymptotic consistency was established.
\begin{theorem}[Asymptotic consistency~\cite{ishikawa2025koopman}]\label{thm:asymptotic}
Let $k$ be the Gaussian kernel or the exponential kernel (see \Cref{ex:kernels} for the definitions), and suppose that \Cref{as:domain} holds for all $m \in \N$.
Suppose also that the data points are sampled independently from a distribution with a compactly supported density that is bounded away from zero on some nonempty open set.
Then, almost surely, the JetEDMD estimator converges to the target in the Frobenius norm when the number of samples $N$ tends to infinity and, subsequently, $n$ also tends to infinity:
\begin{equation}
    \lim_{n \to \infty} \lim_{N \to \infty} \big\| \widehat{\mathbf{A}}_{m,n,N} - \mathbf{A}_m \big\|_F = 0.
    \label{eq:asymptotic_consistency}
\end{equation}
\end{theorem}
\begin{proof}
This is Theorem~7.4 of~\cite{ishikawa2025koopman}, which is based on the error bound in Theorem~6.15 therein (numbering of the arXiv version~3).
There, the target of estimation is the restriction $\mathcal{A}_F^*|_{V_m}$ of the adjoint operator.
For the orthonormal basis $\{v_i\}_{i=1}^{r_m}$, its representation matrix and the corresponding estimator are the transposes of $\mathbf{A}_m$ and $\widehat{\mathbf{A}}_{m,n,N}$, respectively.
Since the Frobenius norm is invariant under transposition, the statement follows.
\end{proof}

\subsection{Finite-data exactness of JetEDMD}\label{subsec:finite_exactness}

In contrast to this asymptotic result, we show that the JetEDMD estimator is exact with finitely many samples whenever the generator maps $V_m$ into $V_n$.
\begin{theorem}[Finite-data exactness]\label{thm:exactness}
Let $m \leq n$ and $r_n \leq N$, and suppose that the data points are in general position, i.e., $\bm{\Psi}_{n,N}$ has full row rank.
If
\begin{equation}
    \mathcal{A}_F V_m \subset V_n,
    \label{eq:inclusion}
\end{equation}
then
\begin{equation}
    \widehat{\mathbf{A}}_{m,n,N} = \mathbf{A}_m.
    \label{eq:exactness}
\end{equation}
\end{theorem}
\begin{proof}
It suffices to show that the two matrices coincide entrywise.
By \eqref{eq:AF_entries_simple} and \eqref{eq:estimator}, the difference of their $(i,j)$ entries is
\begin{equation}
    (\widehat{\mathbf{A}}_{m,n,N})_{ij} - (\mathbf{A}_m)_{ij} = \big( \bm{\Psi}_{m,N}\, \mathbf{G}_{n,N}^{+}\, \bm{\Psi}'^{\top}_{m,N} \big)_{ij} - \langle \mathcal{A}_F v_j, v_i \rangle_{H_k}.
    \label{eq:entry_difference}
\end{equation}

We view the first term of \eqref{eq:entry_difference} as the product of $\bm{\Psi}_{m,N} \mathbf{G}_{n,N}^{+}$ and $\bm{\Psi}'^{\top}_{m,N}$.
By \eqref{eq:Psi_prime}, the entries of the latter are the values of $\mathcal{A}_F v_j$ at the data points, and $\mathcal{A}_F v_j \in H_k$ by \Cref{as:domain}, which follows from \eqref{eq:inclusion}.
Hence, by the reproducing property \eqref{eq:reproducing} and the linearity of the inner product,
\begin{equation}
    \begin{aligned}
    (\widehat{\mathbf{A}}_{m,n,N})_{ij}
    &= \sum_{\ell=1}^{N} \big( \bm{\Psi}_{m,N} \mathbf{G}_{n,N}^{+} \big)_{i\ell}\, (\mathcal{A}_F v_j)(x^{(\ell)}) \\
    &= \Big\langle \mathcal{A}_F v_j,\ \sum_{\ell=1}^{N} \big( \bm{\Psi}_{m,N} \mathbf{G}_{n,N}^{+} \big)_{i\ell}\, k(x^{(\ell)}, \cdot) \Big\rangle_{H_k}.
    \end{aligned}
    \label{eq:estimator_entry_sum}
\end{equation}
We denote the function paired with $\mathcal{A}_F v_j$ by
\begin{equation}
    u_i := \sum_{\ell=1}^{N} \big( \bm{\Psi}_{m,N} \mathbf{G}_{n,N}^{+} \big)_{i\ell}\, k(x^{(\ell)}, \cdot).
    \label{eq:ui}
\end{equation}
Then $(\widehat{\mathbf{A}}_{m,n,N})_{ij} = \langle \mathcal{A}_F v_j, u_i \rangle_{H_k}$, and \eqref{eq:entry_difference} becomes
\begin{equation}
    (\widehat{\mathbf{A}}_{m,n,N})_{ij} - (\mathbf{A}_m)_{ij} = \langle \mathcal{A}_F v_j, u_i - v_i \rangle_{H_k}.
    \label{eq:difference_inner}
\end{equation}
The error is thus determined by how much $u_i$, a linear combination of the functions $k(x^{(\ell)}, \cdot)$, differs from $v_i$.

By the assumption that $r_n \leq N$ and the data points are in general position, $\bm{\Psi}_{n,N}$ has full row rank, and this implies\footnote{Note that $v_i \in V_m \subset V_n$ for $i \leq r_m$, while $\pi_n$ projects onto the larger space $V_n$.
Thus \eqref{eq:ui_projection} states not only that the $V_m$-component of $u_i$ is $v_i$, i.e., $\pi_m u_i = v_i$, but also that $u_i$ has no component in the directions of $V_n$ orthogonal to $V_m$.
The weaker statement $\pi_m u_i = v_i$ would not suffice to exploit the inclusion $\mathcal{A}_F V_m \subset V_n$.}
\begin{equation}
    \pi_n u_i = v_i, \qquad i = 1, \dots, r_m.
    \label{eq:ui_projection}
\end{equation}
This is because $\pi_n u_i$ and $v_i$ are both elements of the finite-dimensional subspace $V_n$, and $\{v_a\}_{a=1}^{r_n}$ is an orthonormal basis of $V_n$; hence it suffices to show that their inner products with $v_a$ coincide for all $a = 1, \dots, r_n$.
By orthonormality, $\langle v_i, v_a \rangle_{H_k} = \delta_{ia}$, so it remains to show that $\langle \pi_n u_i, v_a \rangle_{H_k} = \delta_{ia}$.
Indeed,
\begin{equation}
    \begin{aligned}
    \langle \pi_n u_i, v_a \rangle_{H_k}
    &= \langle u_i, v_a \rangle_{H_k}
    = \sum_{\ell=1}^{N} \big( \bm{\Psi}_{m,N} \mathbf{G}_{n,N}^{+} \big)_{i\ell}\, v_a(x^{(\ell)}) \\
    &= \big( \bm{\Psi}_{m,N} \mathbf{G}_{n,N}^{+} \bm{\Psi}_{n,N}^\top \big)_{ia}
    = \delta_{ia}.
    \end{aligned}
    \label{eq:ui_coordinates}
\end{equation}
The first equality holds since $\pi_n$ is self-adjoint and $\pi_n v_a = v_a$, and the last one since $\bm{\Psi}_{m,N}$ consists of the first $r_m$ rows of $\bm{\Psi}_{n,N}$ and
\begin{equation}
    \bm{\Psi}_{n,N} \mathbf{G}_{n,N}^{+} \bm{\Psi}_{n,N}^\top
    = \bm{\Psi}_{n,N} \big( \bm{\Psi}_{n,N}^\top \bm{\Psi}_{n,N} \big)^{+} \bm{\Psi}_{n,N}^\top
    = \bm{\Psi}_{n,N} \bm{\Psi}_{n,N}^{+}
    = \mathbf{I}_{r_n}.
    \label{eq:full_rank_identity}
\end{equation}
Here, the second equality is the general identity $(\bm{\Psi}^\top \bm{\Psi})^{+} \bm{\Psi}^\top = \bm{\Psi}^{+}$ for the Moore--Penrose pseudo-inverse, which holds without any rank condition.
The matrix $\bm{\Psi}_{n,N} \bm{\Psi}_{n,N}^{+}$ is the orthogonal projection onto the column space of $\bm{\Psi}_{n,N}$ in $\R^{r_n}$; since $\bm{\Psi}_{n,N}$ has full row rank, this column space is the whole of $\R^{r_n}$, and the projection is the identity.
This proves \eqref{eq:ui_projection}.

We decompose $u_i$ into its component in $V_n$ and the remainder, and apply \eqref{eq:ui_projection} to the former:
\begin{equation}
    u_i = \pi_n u_i + (I - \pi_n) u_i = v_i + (I - \pi_n) u_i.
    \label{eq:ui_decomposition}
\end{equation}
Substituting this into \eqref{eq:difference_inner}, the terms $v_i$ cancel, and we obtain
\begin{equation}
    (\widehat{\mathbf{A}}_{m,n,N})_{ij} - (\mathbf{A}_m)_{ij} = \langle \mathcal{A}_F v_j, (I - \pi_n) u_i \rangle_{H_k}.
    \label{eq:difference_residual}
\end{equation}
Since $I - \pi_n$ is self-adjoint, it can be moved to the side of $\mathcal{A}_F v_j$:
\begin{equation}
    (\widehat{\mathbf{A}}_{m,n,N})_{ij} - (\mathbf{A}_m)_{ij} = \langle (I - \pi_n) \mathcal{A}_F v_j, u_i \rangle_{H_k}.
    \label{eq:difference_closure}
\end{equation}
By \eqref{eq:inclusion}, $(I - \pi_n) \mathcal{A}_F v_j = 0$ for all $j = 1, \dots, r_m$, and the error vanishes.
\end{proof}
\Cref{thm:exactness} does not contradict \Cref{thm:asymptotic} in \cite{ishikawa2025koopman}, which only states that the error vanishes in the limit.
The inclusion \eqref{eq:inclusion} is used only in the last step of the proof; without it, the same argument yields an error bound, whose relation to the error analysis of~\cite{ishikawa2025koopman} is discussed in \Cref{supp:error_analysis} of the supplementary material.
\begin{rmk}
The classical condition for exactness of EDMD in \Cref{prop:classical} is the invariance~\eqref{eq:invariance} of the dictionary space.
\Cref{thm:exactness} requires only the inclusion \eqref{eq:inclusion} into a possibly larger space; $V_m$ itself need not be invariant.
This relaxation is what allows genuinely nonlinear polynomial vector fields to be handled exactly, as shown below.
\end{rmk}
\begin{rmk}[The converse does not hold]\label{rmk:converse}
The inclusion \eqref{eq:inclusion} is sufficient for the exactness \eqref{eq:exactness}, but it is not necessary.
By \eqref{eq:difference_closure}, the definition \eqref{eq:ui} of $u_i$, and the reproducing property \eqref{eq:reproducing}, the error is a linear combination of the values of the residuals $(I - \pi_n) \mathcal{A}_F v_j$ at the data points.
Hence the error also vanishes if these residuals vanish at every data point, even if they are not identically zero.
For example, let $d = 1$, $p = 0$, and $F(x) = x + x^2 - x^3$, and let $k$ be the exponential kernel centered at $p$ (\Cref{ex:kernels}), for which $V_m = \mathcal{P}_m$ and the monomials are mutually orthogonal in $H_k$.
Take $m = n = 1$ and the $N = r_1 = 2$ data points $x^{(1)} = 0$ and $x^{(2)} = 1$, for which $\bm{\Psi}_{1,2}$ has full row rank.
Then $\mathcal{A}_F x = F$ does not belong to $V_1$, so that \eqref{eq:inclusion} fails.
Nevertheless, the residual $(I - \pi_1) \mathcal{A}_F x = x^2 - x^3$ vanishes at both data points, and hence $\widehat{\mathbf{A}}_{1,1,2} = \mathbf{A}_1$.
In this example, the data cannot distinguish $F$ from its linear part.
\end{rmk}

We next describe a class of dynamical systems for which the inclusion \eqref{eq:inclusion} holds.
The two assumptions below quantify how much the generator raises the index $m$ of $V_m$, through the degree of $F$ and the shift caused by differentiation, and thereby determine how large $n$ must be (\Cref{prop:inclusion}).
\begin{assumption}[Polynomial vector field]\label{as:polynomial}
Each component $F_i$ of the vector field $F$ is a polynomial.
\end{assumption}
\begin{assumption}[Finite degree of differentiation]\label{as:kernel_degree}
There exists $s \in \mathbb{Z}$ such that $\partial_{x_l} V_m \subset V_{m+s}$ for all $m \in \N$ and $l = 1, \dots, d$, where $V_j := \{0\}$ for $j < 0$.
Moreover, $(x_l - p_l) V_m \subset V_{m+1}$ for all $m \in \N$ and $l = 1, \dots, d$, that is, multiplication by each coordinate raises the index by at most one.
\end{assumption}
\begin{definition}[Degrees]\label{def:degrees}
Under \Cref{as:polynomial}, the degree of $F$ is defined by
\begin{equation}
    \deg F := \max_{i = 1, \dots, d} \deg F_i.
    \label{eq:deg_F}
\end{equation}
Under \Cref{as:kernel_degree}, the degree of differentiation with respect to $k$ is defined by
\begin{equation}
    \deg_k \partial := \min \big\{ s \in \mathbb{Z} \;\big|\; \partial_{x_l} V_m \subset V_{m+s} \text{ for all } m \in \N \text{ and } l = 1, \dots, d \big\}.
    \label{eq:deg_k}
\end{equation}
\end{definition}
\Cref{as:polynomial} concerns the dynamics, whereas \Cref{as:kernel_degree} concerns only the kernel $k$ and the point $p$.
The latter is satisfied by the following class of kernels.
For $m \in \N$, let $\mathcal{P}_m$ denote the space of polynomials on $\R^{d}$ with real coefficients of degree at most $m$, and let $\mathcal{P}_j := \{0\}$ for $j < 0$.
\begin{proposition}[Kernels with finite degree of differentiation]\label{prop:kernels}
Let $\Sigma \in \R^{d \times d}$ be a symmetric positive definite matrix and $b \in \R^{d}$, let $\phi\colon \R^{d} \to \R$ be a polynomial, and let
\begin{equation}
    k(x, y) = \exp\!\big( \phi(x) + \phi(y) + (x - b)^\top \Sigma\, (y - b) \big).
    \label{eq:kernel_class}
\end{equation}
Then $k$ is a smooth positive definite kernel, and $\log k(p, \cdot)$ is a polynomial.
Moreover, $V_m = \{ q\, k(p, \cdot) \mid q \in \mathcal{P}_m \}$ for all $m \in \N$, and \Cref{as:kernel_degree} holds with
\begin{equation}
    \deg_k \partial = \deg \log k(p, \cdot) - 1,
    \label{eq:kernel_degree_formula}
\end{equation}
where the degree of a constant is taken to be $0$.
\end{proposition}
\begin{proof}
The kernel $k$ is positive definite as the product of the positive definite kernels $e^{\phi(x)} e^{\phi(y)}$ and $\exp( (x - b)^\top \Sigma\, (y - b) )$ \cite{steinwart2008support}, and
\begin{equation}
    \log k(p, y) = \phi(p) + \phi(y) + (p - b)^\top \Sigma\, (y - b)
    \label{eq:log_kernel}
\end{equation}
is a polynomial in $y$.
We first determine $V_m$.
Since $\partial_{x_l} k(x, y) = \big( \partial_l \phi(x) + (\Sigma (y - b))_l \big)\, k(x, y)$, induction on $|\alpha|$ shows that
\begin{equation}
    v_{p,\alpha}(y) = q_\alpha(y)\, k(p, y), \qquad q_\alpha(y) = \big( \Sigma (y - b) \big)^\alpha + (\text{terms of degree less than } |\alpha|).
    \label{eq:jet_polynomial}
\end{equation}
Since $\Sigma$ is invertible, the leading terms $( \Sigma (y - b) )^\alpha$ are linearly independent, so $\{q_\alpha\}_{|\alpha| \leq m}$ is a basis of $\mathcal{P}_m$, and hence $V_m = \{ q\, k(p, \cdot) \mid q \in \mathcal{P}_m \}$.
Since $k(p, \cdot)$ has no zeros, $q\, k(p, \cdot) \in V_j$ if and only if $q \in \mathcal{P}_j$.
In particular, $(x_l - p_l) V_m \subset V_{m+1}$, because multiplication by $x_l - p_l$ maps $\mathcal{P}_m$ into $\mathcal{P}_{m+1}$.
It remains to compute $\deg_k \partial$.
For $q \in \mathcal{P}_m$, we have
\begin{equation}
    \partial_{x_l} \big( q\, k(p, \cdot) \big) = \big( \partial_{x_l} q + q\, \partial_{x_l} \log k(p, \cdot) \big)\, k(p, \cdot).
    \label{eq:derivative_of_product}
\end{equation}
The left-hand side belongs to $V_j$ if and only if the polynomial in the parentheses has degree at most $j$.
If $\log k(p, \cdot)$ is constant, this polynomial is $\partial_{x_l} q$, so differentiation lowers the degree by one, which is optimal since $\partial_{x_1} x_1 = 1$.
Otherwise, its degree is at most $m + \deg \log k(p, \cdot) - 1$, and equality is attained when $\deg q = m$ and $\partial_{x_l} \log k(p, \cdot)$ has degree $\deg \log k(p, \cdot) - 1$; such $l$ exists since $\log k(p, \cdot)$ is not constant.
\end{proof}
\begin{rmk}[On the form of the kernel]\label{rmk:kernel_form}
The two properties on which this proof rests are not specific to \eqref{eq:kernel_class}.
They are forced by \Cref{as:kernel_degree} for any smooth positive definite kernel with $k(p, p) > 0$.
Indeed, the condition on multiplication gives $\{ q\, k(p, \cdot) \mid q \in \mathcal{P}_m \} \subset V_m$ by induction on $m$, and equality holds because $\dim V_m \leq \dim \mathcal{P}_m$.
Applying the condition on differentiation to $k(p, \cdot) \in V_0$ then shows that each $\partial_{x_l} k(p, \cdot)$ is a polynomial multiple of $k(p, \cdot)$, which implies that $k(p, \cdot)$ is the exponential of a polynomial.
Hence $\deg_k \partial = \deg \log k(p, \cdot) - 1$ whenever \Cref{as:kernel_degree} holds, and the polynomial $\phi$ in \eqref{eq:kernel_class} accounts for this freedom.
\end{rmk}
The two kernels used in~\cite{ishikawa2025koopman} belong to this class.
\begin{example}[Exponential and Gaussian kernels]\label{ex:kernels}
Let $\sigma > 0$ and $b \in \R^{d}$.
\begin{enumerate}
    \item The \emph{exponential kernel} centered at $b$ is defined by
    \begin{equation}
        k^{\mathrm{e}}(x, y) := \exp\!\Big( \frac{(x - b)^\top (y - b)}{\sigma^2} \Big).
        \label{eq:exponential_kernel}
    \end{equation}
    This is \eqref{eq:kernel_class} with $\Sigma = \sigma^{-2} I$ and $\phi = 0$, and $\log k^{\mathrm{e}}(p, y) = (p - b)^\top (y - b) / \sigma^2$.
    If $b = p$, this vanishes, so that $V_m = \mathcal{P}_m$ and $\deg_{k^{\mathrm{e}}} \partial = -1$.
    If $b \neq p$, it has degree $1$, and $\deg_{k^{\mathrm{e}}} \partial = 0$.
    \item The \emph{Gaussian kernel} is defined by
    \begin{equation}
        k^{\mathrm{g}}(x, y) := \exp\!\Big( -\frac{|x - y|^2}{2 \sigma^2} \Big).
        \label{eq:gaussian_kernel}
    \end{equation}
    This is \eqref{eq:kernel_class} with $\Sigma = \sigma^{-2} I$ and $\phi(x) = -|x - b|^2 / (2 \sigma^2)$ for any $b \in \R^{d}$, and $\log k^{\mathrm{g}}(p, y) = -|y - p|^2 / (2 \sigma^2)$.
    Hence $V_m = \{ q(y)\, e^{-|y - p|^2 / (2 \sigma^2)} \mid q \in \mathcal{P}_m \}$ and $\deg_{k^{\mathrm{g}}} \partial = 1$.
\end{enumerate}
\end{example}
Under these two assumptions, the inclusion \eqref{eq:inclusion} holds for sufficiently large $n$.
\begin{proposition}[Inclusion for polynomial vector fields]\label{prop:inclusion}
Under \Cref{as:polynomial,as:kernel_degree}, if $n \geq m + \deg F + \deg_k \partial$, then $\mathcal{A}_F V_m \subset V_n$.
\end{proposition}
\begin{proof}
Let $v \in V_m$, and write $s := \deg_k \partial$.
By \Cref{as:kernel_degree}, $\partial_{x_l} v \in V_{m+s}$ for $l = 1, \dots, d$.
By \Cref{as:polynomial}, each component of $F$ can be expanded around $p$ as
\begin{equation}
    F_l(x) = \sum_{|\beta| \leq \deg F} c_{l,\beta}\, (x - p)^\beta, \qquad c_{l,\beta} \in \R.
    \label{eq:F_expansion}
\end{equation}
Since multiplication by each coordinate $x_i - p_i$ raises the index by at most one, applying it $|\beta|$ times gives $(x - p)^\beta\, \partial_{x_l} v \in V_{m+s+|\beta|} \subset V_{m+s+\deg F}$ for $|\beta| \leq \deg F$.
Hence, by the definition \eqref{eq:koopman_generator} of the generator,
\begin{equation}
    \mathcal{A}_F v = \sum_{l=1}^{d} F_l\, \partial_{x_l} v = \sum_{l=1}^{d} \sum_{|\beta| \leq \deg F} c_{l,\beta}\, (x - p)^\beta\, \partial_{x_l} v \in V_{m + \deg F + \deg_k \partial} \subset V_n.
    \label{eq:inclusion_proof}
\end{equation}
\end{proof}
Combining \Cref{thm:exactness} and \Cref{prop:inclusion}, we obtain the following.
\begin{corollary}[Exactness for polynomial vector fields]\label{cor:polynomial}
Let $m \leq n$, and suppose that \Cref{as:polynomial,as:kernel_degree} hold.
If $n \geq m + \deg F + \deg_k \partial$ and $r_n \leq N$ with the data points in general position, then $\widehat{\mathbf{A}}_{m,n,N} = \mathbf{A}_m$.
\end{corollary}
\begin{rmk}[Relation to the classical exactness of EDMD]\label{rmk:classical}
For $n = m$, the inclusion \eqref{eq:inclusion} is the invariance \eqref{eq:invariance}, and \Cref{thm:exactness} reduces to \Cref{prop:classical}.
The condition of \Cref{cor:polynomial} then becomes $\deg F + \deg_k \partial \leq 0$, and its meaning depends on the kernel.

For the exponential kernel centered at $p$, we have $V_m = \mathcal{P}_m$ and $\deg_k \partial = -1$, so the condition reads $\deg F \leq 1$, i.e., $F$ is affine.
This is the classical result for EDMD with polynomial dictionaries.
In this case, the condition is also necessary for the invariance when $m \geq 1$: if $\mathcal{A}_F \mathcal{P}_m \subset \mathcal{P}_m$, then $F_l = \mathcal{A}_F (x_l - p_l)$ is a polynomial, and $\mathcal{A}_F (x_l - p_l)^m = m (x_l - p_l)^{m-1} F_l \in \mathcal{P}_m$ implies $\deg F_l \leq 1$.

For the Gaussian kernel, we have $\deg_k \partial = 1$, and the condition is satisfied only by the trivial vector field $F = 0$, since $F(p) = 0$.
Here, however, the condition is sufficient but not necessary: if $F(x) = S (x - p)$ with a skew-symmetric matrix $S$, then $\mathcal{A}_F$ annihilates the factor $e^{-|x - p|^2 / (2 \sigma^2)}$, and $V_m$ is invariant.

In both cases, choosing $n > m$ removes the restriction on the degree of $F$.
\end{rmk}

\subsection{Numerical example}\label{subsec:numerical}

\begin{figure}[H]
    \centering
    \adjustimage{width=\linewidth, trim=0 0 0 {0.06\height}, clip}{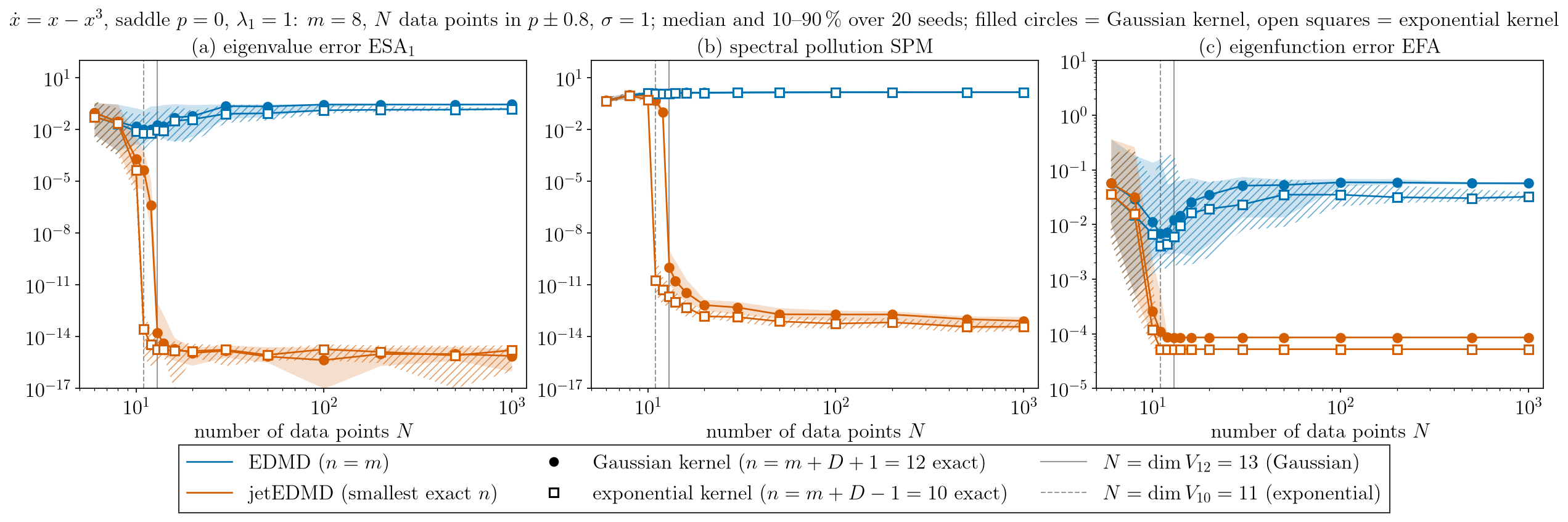}
    \caption{Finite-data exactness of JetEDMD for $\dot{x} = x - x^3$ at the unstable equilibrium $p = 0$ ($\lambda_1 = 1$), with $m = 8$ and $\sigma = 1$.
    Errors are plotted against the number $N$ of velocity samples $(x^{(\ell)}, F(x^{(\ell)}))$, with $x^{(\ell)}$ drawn uniformly from $[-0.8, 0.8]$; lines show the median and bands the 10--90\% range over 20 random seeds.
    Filled circles and shaded bands: Gaussian kernel; open squares and hatched bands: exponential kernel centered at $p$.
    (a) Error of the eigenvalue $\lambda_1$ (ESA$_1$).
    (b) Spectral pollution (SPM).
    (c) Eigenfunction error (EFA), evaluated with $\Delta t = 0.5$ at 50 test points in $[-0.3, 0.3]$.
    EDMD (blue) uses $n = m$, and JetEDMD (orange) uses $n = m + \deg F + \deg_k \partial$, i.e., $n = 12$ for the Gaussian kernel and $n = 10$ for the exponential kernel ($D = \deg F = 3$ in the legend).
    The vertical lines mark $N = r_n = \dim V_n$, i.e., $N = 13$ for the Gaussian kernel (solid) and $N = 11$ for the exponential kernel (dashed), from which on JetEDMD is exact.}
    \label{fig:N_vs_error}
\end{figure}

We illustrate \Cref{cor:polynomial} numerically for $F(x) = x - x^3$ around the unstable equilibrium $p = 0$, at which the linearization has eigenvalue $\lambda_1 = 1$.
We use the two kernels of \Cref{ex:kernels} with $\sigma = 1$, where the exponential kernel is centered at $p$.
With $m = 8$, we compare EDMD ($n = m$) and JetEDMD with the smallest $n$ allowed by \Cref{cor:polynomial}, $n = m + \deg F + \deg_k \partial$, as the number of samples $N$ increases (\Cref{fig:N_vs_error}).
Since $\deg F = 3$, this gives $n = 12$ for the Gaussian kernel ($\deg_k \partial = 1$) and $n = 10$ for the exponential kernel ($\deg_k \partial = -1$), and exactness is predicted for $N \geq r_n = 13$ and $N \geq r_n = 11$, respectively.
For both kernels, the eigenvalue error of JetEDMD drops abruptly to the level of rounding errors exactly when $N$ reaches the predicted value, and the spectral pollution falls by many orders of magnitude at the same point.
The eigenfunction error settles at a constant value, which is the error of the exact matrix $\mathbf{A}_m$ caused by the truncation at order $m$ and not by the estimation.
The exponential kernel, for which differentiation lowers the degree, thus requires fewer samples than the Gaussian kernel.
In contrast, the errors of EDMD remain bounded away from zero for all $N$ shown, and increasing $N$ does not remove them.
The error metrics are those of~\cite{mauroy2026analytic}; their definitions are given in \Cref{supp:metrics} of the supplementary material.

\section{Application of the Exactness of JetEDMD}\label{sec:application}

\Cref{sec:exact} showed that, by introducing the parameter $n$ separately from $m$, JetEDMD extends EDMD and enlarges the class of dynamical systems for which the estimate is exact.
In both EDMD and JetEDMD, the parameter $m$ specifies the finite-dimensional subspace $V_m$ to which the generator $\mathcal{A}_F$ is restricted.
Since $V_m$ is spanned by the jets $\{v_{p,\alpha}\}_{|\alpha| \leq m}$ at the equilibrium $p$, restricting $\mathcal{A}_F$ to $V_m$ amounts to computing the Taylor expansions of the Koopman eigenfunctions at $p$ truncated at order $m$.
This is common to EDMD and JetEDMD.
The difference is that, in JetEDMD, choosing $n$ appropriately makes these truncated Taylor expansions exact.
Although the observables are real-valued, the real matrix $\mathbf{A}_m$ may have complex eigenvalues, and a complex eigenvector then represents a complex-valued eigenfunction as the corresponding complex linear combination of the basis functions $\{v_i\}_{i=1}^{r_m}$.

One application of exact Taylor coefficients is the analytic continuation \cite{busam2009complex} of the eigenfunctions beyond the radius of convergence of their Taylor series.
Among the various methods of analytic continuation, we use Pad\'e approximation \cite{baker1996pade}, which constructs a rational function from the Taylor coefficients up to order $m$.
If the eigenfunction itself is rational, it is recovered exactly once $m$ and the degrees of the rational function are sufficiently large.
Otherwise, the poles of the resulting rational function are expected to indicate the singularities of the eigenfunction.
Since analytic continuation is highly sensitive to errors in the coefficients \cite{trefethen2020quantifying}, the exactness established in \Cref{sec:exact} becomes essential here.

\begin{example}[Pad\'e approximation of a rational function]\label{ex:pade}
Consider the rational function $h(s) = s/(1-s)$ on $\C$, whose Taylor series $h(s) = s + s^2 + s^3 + \cdots$ at $s = 0$ converges only for $|s| < 1$.
We seek $P(s)/Q(s)$ with
\begin{equation}
    P(s) = p_0 + p_1 s, \qquad Q(s) = 1 + q_1 s,
    \label{eq:pade_example_form}
\end{equation}
such that $h Q - P = O(s^3)$.
The three unknowns $p_0, p_1, q_1$ are determined uniquely by the three Taylor coefficients of $h$ up to order two: $p_0 = 0$, $p_1 = 1$, $q_1 = -1$.
Hence
\begin{equation}
    \frac{P(s)}{Q(s)} = \frac{s}{1 - s} = h(s).
    \label{eq:pade_example}
\end{equation}
The Taylor coefficients at a single point, which only define $h$ locally, thus determine $h$ on all of $\C$, including its pole at $s = 1$ outside the disk of convergence.
\end{example}

\subsection{One-dimensional polynomial vector field with three fixed points}\label{subsec:1d}

\begin{figure}[H]
    \centering
    \adjustimage{width=\linewidth, trim=0 0 0 {0.06\height}, clip}{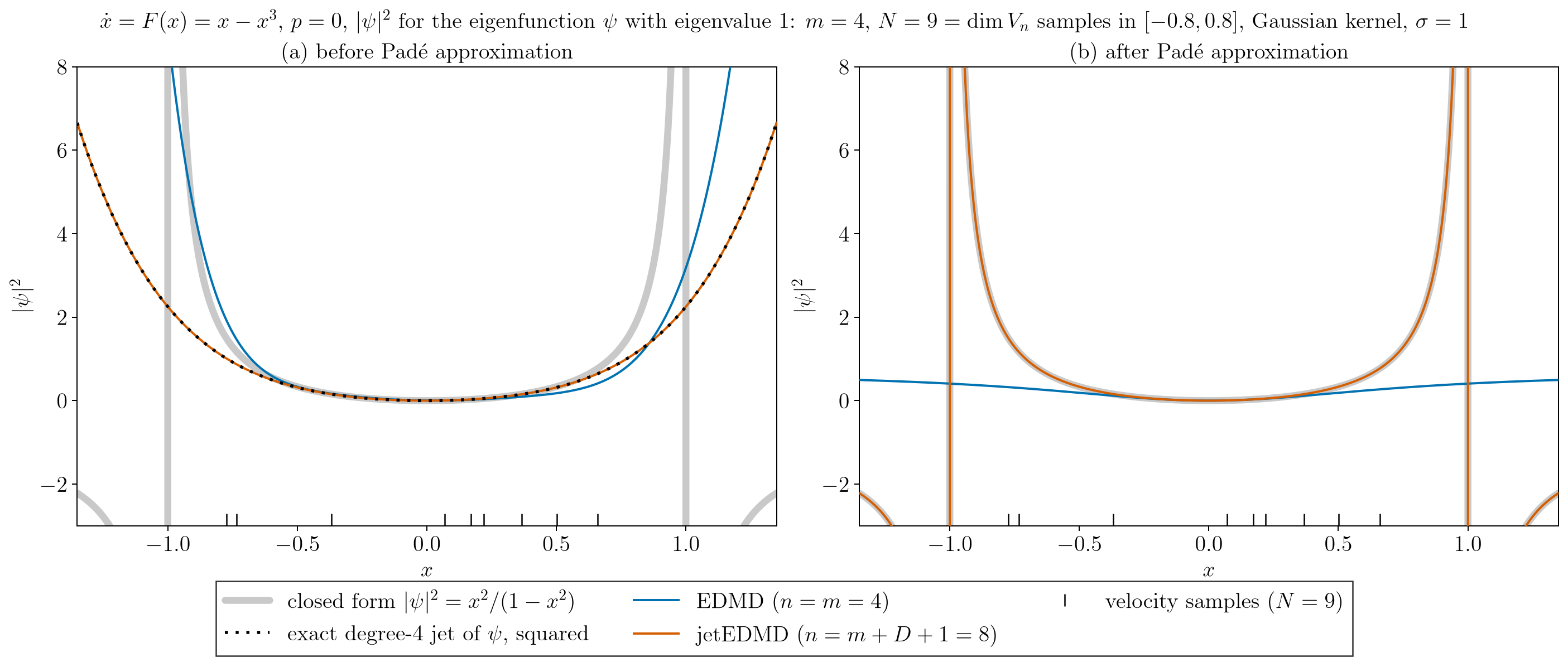}
    \caption{Exact Taylor coefficients from JetEDMD and their analytic continuation by Pad\'e approximation, for $\dot{x} = x - x^3$ at the unstable equilibrium $p = 0$.
    The target is $|\psi|^2 = x^2/(1 - x^2)$, where $\psi = x / \sqrt{1 - x^2}$ is the Koopman eigenfunction with eigenvalue $1$; its poles $x = \pm 1$ lie on the attractor.
    Both estimators use $m = 4$, the Gaussian kernel with $\sigma = 1$, and $N = 9$ velocity samples in $[-0.8, 0.8]$ (ticks).
    (a) Squared modulus of the Taylor polynomial of $\psi$ of degree $m$, obtained from the eigenvector for the eigenvalue closest to $1$.
    JetEDMD with $n = m + \deg F + \deg_k \partial = 8$, for which $N = r_n$, coincides with the result for the exact Taylor polynomial (dotted), as guaranteed by \Cref{cor:polynomial}, whereas EDMD ($n = m = 4$) does not.
    (b) Pad\'e approximants of $|\psi|^2$ constructed from the same coefficients.
    JetEDMD recovers the closed form, including the poles at $x = \pm 1$ outside the sampled interval, whereas EDMD loses this structure.}
    \label{fig:edmd_vs_jet}
\end{figure}

We first demonstrate this for the one-dimensional polynomial vector field $F(x) = x - x^3$, which satisfies the assumptions of \Cref{sec:exact} with $\deg F = 3$.
Its equilibrium $p = 0$ is unstable, and the attractor consists of the stable equilibria $x = \pm 1$.
The Koopman eigenfunction with eigenvalue $1$ is $\psi = x / \sqrt{1 - x^2}$, which is not rational, but $|\psi|^2 = x^2/(1 - x^2)$ is.
We compute the Taylor expansion of $\psi$ at $p$ up to order $m = 4$, form that of $|\psi|^2$ up to the same order, and apply Pad\'e approximation to it (\Cref{fig:edmd_vs_jet}).
With JetEDMD, the Taylor coefficients are exact, and the resulting rational function recovers the poles on the attractor, whereas EDMD yields coefficients for which this structure is lost.

\subsection{Two-dimensional system with a limit cycle}\label{subsec:hopf}

We next consider two-dimensional examples whose attractor is a limit cycle surrounding the unstable equilibrium $p = 0$.
As in the one-dimensional example, we estimate the Taylor coefficients of a complex-valued eigenfunction $\psi$ and form those of $|\psi|^2 = \psi \overline{\psi}$ up to order $m$.
We then apply one-dimensional Pad\'e approximation along $72$ rays emanating from $p$ and record the first pole on each ray (see \Cref{supp:pade} for details).

\begin{figure}[H]
    \centering
    \adjustimage{width=\linewidth, trim={0.08\width} 0 {0.08\width} {0.036\height}, clip}{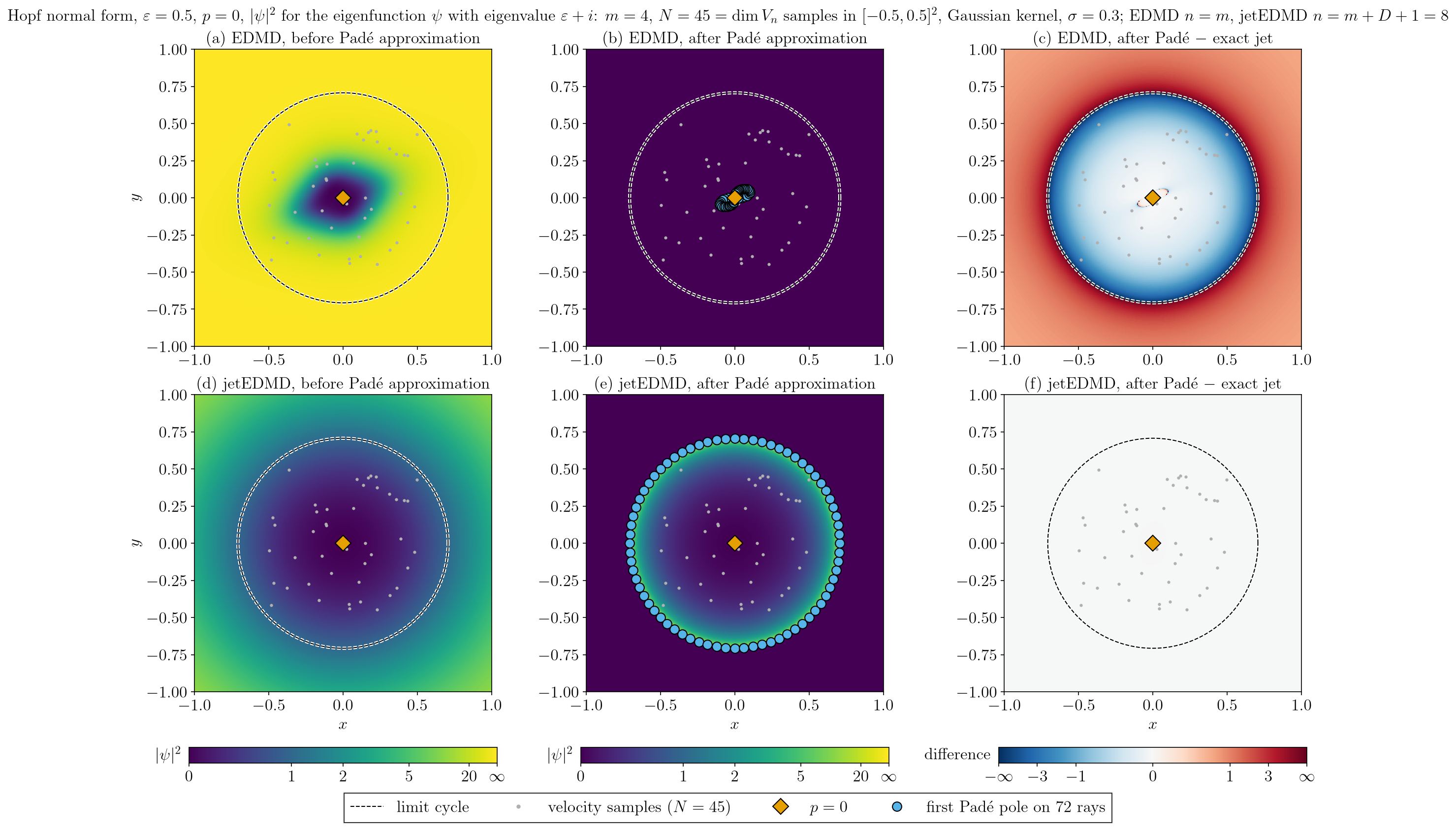}
    \caption{Hopf normal form~\eqref{eq:hopf} with $\varepsilon = 0.5$ and $\omega = 1$: $|\psi|^2$ in~\eqref{eq:hopf_eigenfunction} for the eigenfunction $\psi$ with eigenvalue $\varepsilon + \mathrm{i}\omega$.
    Both estimators use $m = 4$, the Gaussian kernel with $\sigma = 0.3$, and $N = 45 = r_n$ velocity samples drawn uniformly from the square $[-0.5, 0.5]^2$ (grey dots); EDMD uses $n = m$ and JetEDMD $n = m + \deg F + \deg_k \partial = 8$.
    Top row: EDMD; bottom row: JetEDMD.
    (a, d) Taylor polynomials of $|\psi|^2$ of degree $m$, formed from the estimated Taylor coefficients of $\psi$.
    (b, e) Pad\'e approximants along $72$ rays from $p = 0$ (diamond), with the first pole on each ray (blue circles).
    (c, f) Difference from the Pad\'e approximant constructed from the exact Taylor coefficients.
    The dashed curve is the limit cycle.
    In (a, b, d, e), negative values are displayed as zero.}
    \label{fig:hopf}
\end{figure}

The first example is the Hopf normal form \cite{strogatz2018nonlinear}
\begin{equation}
    \begin{cases}
        \dot{x}_1 = \varepsilon x_1 - \omega x_2 - x_1 (x_1^2 + x_2^2), \\
        \dot{x}_2 = \omega x_1 + \varepsilon x_2 - x_2 (x_1^2 + x_2^2),
    \end{cases}
    \label{eq:hopf}
\end{equation}
with $\varepsilon = 0.5$ and $\omega = 1$, whose limit cycle is the circle of radius $\sqrt{\varepsilon}$.
In polar coordinates, $\dot{r} = r(\varepsilon - r^2)$ and $\dot{\theta} = \omega$, and $\psi = r e^{\mathrm{i}\theta} / \sqrt{\varepsilon - r^2}$ is a Koopman eigenfunction with eigenvalue $\varepsilon + \mathrm{i}\omega$.
Its squared modulus
\begin{equation}
    |\psi|^2 = \frac{r^2}{\varepsilon - r^2}
    \label{eq:hopf_eigenfunction}
\end{equation}
is an eigenfunction with eigenvalue $2\varepsilon = 1$ that diverges on the limit cycle.
Along each ray it is a rational function, as in \Cref{ex:pade}.
Since $\deg F = 3$ and $\deg_k \partial = 1$ for the Gaussian kernel, \Cref{cor:polynomial} guarantees exactness for $n = m + 4$.
As shown in \Cref{fig:hopf}, with $m = 4$ and $n = 8$, the poles of the Pad\'e approximants obtained by JetEDMD lie on the limit cycle, and the approximant coincides with the one constructed from the exact Taylor coefficients, whereas EDMD loses this structure.
For the samples used in \Cref{fig:hopf}, JetEDMD returns a pole on all $72$ rays, and the relative error of its radius is at the level of rounding errors (at most $4.9 \times 10^{-13}$).
EDMD returns no pole on $34$ of the $72$ rays, and the poles on the remaining rays are spurious ones close to $p$, with a median relative error of $0.90$.

\subsection{Two-dimensional system with a non-algebraic limit cycle}\label{subsec:vdp}

\begin{figure}[H]
    \centering
    \adjustimage{width=\linewidth, trim={0.08\width} 0 {0.08\width} {0.03\height}, clip}{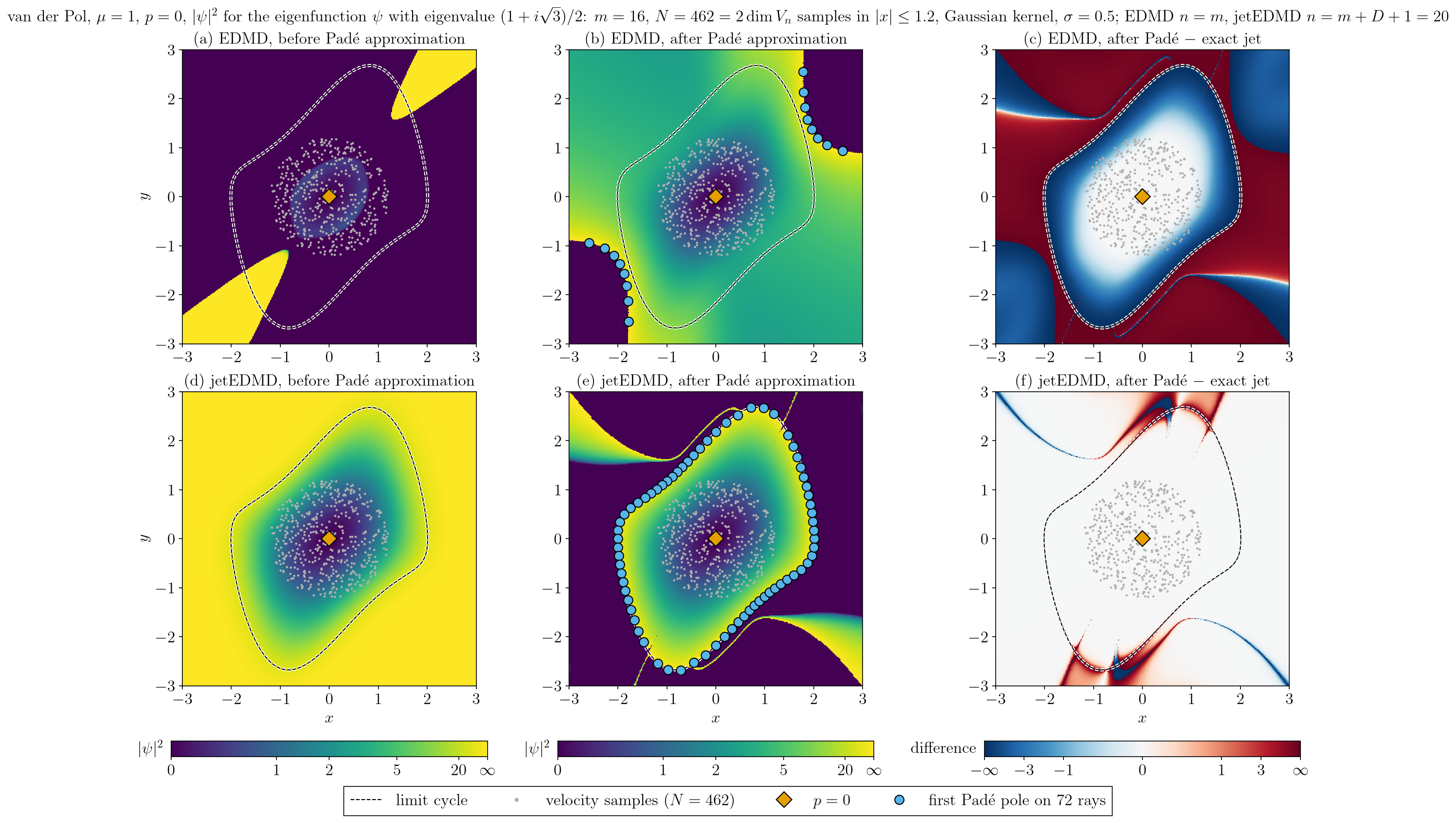}
    \caption{Van der Pol oscillator~\eqref{eq:vdp} with $\mu = 1$: $|\psi|^2$ for the eigenfunction $\psi$ with eigenvalue $(1 + \mathrm{i}\sqrt{3})/2$.
    Both estimators use $m = 16$, the Gaussian kernel with $\sigma = 0.5$, and $N = 462 = 2 r_n$ velocity samples drawn uniformly from the disk $|x| \leq 1.2$ (grey dots); EDMD uses $n = m$ and JetEDMD $n = m + \deg F + \deg_k \partial = 20$.
    Panels and markers are as in \Cref{fig:hopf}.}
    \label{fig:vdp}
\end{figure}

The second example is the van der Pol oscillator \cite{strogatz2018nonlinear}
\begin{equation}
    \begin{cases}
        \dot{x}_1 = x_2, \\
        \dot{x}_2 = \mu (1 - x_1^2) x_2 - x_1,
    \end{cases}
    \label{eq:vdp}
\end{equation}
with $\mu = 1$.
The linearization at $p$ has the eigenvalues $(1 \pm \mathrm{i}\sqrt{3})/2$, and we take $\psi$ to be the eigenfunction with eigenvalue $(1 + \mathrm{i}\sqrt{3})/2$ that is analytic at $p$ and whose differential at $p$ does not vanish, so that $|\psi|^2$ is an eigenfunction with eigenvalue $\mu = 1$.
Unlike the Hopf normal form, the limit cycle of the van der Pol oscillator is not an algebraic curve~\cite{odani1995limit}, i.e., it is not contained in the zero set of any nonzero polynomial.
Hence it cannot be contained in the zero set of the denominator of a rational function, so $|\psi|^2$ is not rational and Pad\'e approximation can only approximate it (see \Cref{subsec:pade_limitations}).
As shown in \Cref{fig:vdp}, with $m = 16$ and $n = 20$, the poles obtained by JetEDMD lie close to the limit cycle, and the approximant agrees with the one constructed from the exact Taylor coefficients in most of the region enclosed by the limit cycle, whereas EDMD fails to capture the limit cycle.
For the samples used in \Cref{fig:vdp}, JetEDMD returns a pole on $70$ of the $72$ rays, and the relative error of its radius with respect to the limit cycle is $4.1 \times 10^{-3}$ in the median and $1.0 \times 10^{-2}$ at most.
On the remaining two rays, in the directions $60^\circ$ and $240^\circ$ from the positive $x_1$-axis, the denominator has no positive real root, and no pole is recorded.
This is not due to the estimation, since the denominator constructed from the exact Taylor coefficients has no positive real root in the same two directions either.
EDMD returns no pole on $44$ of the $72$ rays, and the relative error on the remaining rays is $0.26$ in the median and $3.3$ at most.

The details of Pad\'e approximation required for reproduction are given in \Cref{supp:pade} of the supplementary material.

\section{Discussion}\label{sec:discussion}

Having shown that JetEDMD possesses an exact regime for every polynomial vector field (\Cref{cor:polynomial}), we discuss the meaning of this result, its relation to other methods, the limitations of the application, and future directions.

\subsection{From invariance to inclusion}\label{subsec:inclusion}

The classical condition for exactness of EDMD is the invariance~\eqref{eq:invariance} of the dictionary space $V_m$ (\Cref{prop:classical}).
Our analysis shows that this condition is stronger than necessary: the inclusion $\mathcal{A}_F V_m \subset V_n$ into a larger space $V_n$ already suffices for exactness, provided that $r_n \leq N$ and the data points are in general position.
In this sense, the inclusion identifies a more essential condition for exactness, of which the invariance is the special case $n = m$.

The significance of this relaxation becomes clear for systems with multiple isolated limit sets.
For such systems, the invariance cannot be recovered by enlarging the dictionary.
Indeed, if a finite-dimensional space of continuous observables is invariant, its basis evolves linearly along the trajectories, and it then maps all the $\omega$-limit sets onto one and the same set if all trajectories are precompact and there are more than one, but at most countably many, $\omega$-limit sets~\cite[Theorem~1]{liu2025properties}.
All three examples in \Cref{sec:application} belong to this class: the one-dimensional system $\dot{x} = x - x^3$ has the three equilibria $x = 0, \pm 1$, and the Hopf normal form and the van der Pol oscillator each have an unstable equilibrium surrounded by a limit cycle.
For the kernels of \Cref{ex:kernels} and $m \geq 1$, the functions in $V_m$ distinguish these limit sets, and hence $V_m$ is not invariant for these systems.
Nevertheless, their vector fields are polynomial, and JetEDMD computes $\mathbf{A}_m$ exactly from finitely many samples for every $m$ by \Cref{cor:polynomial}.
Exactness is thus attained for genuinely nonlinear systems that lie beyond the reach of any exact finite-dimensional linear representation of this kind.

This does not contradict the result of~\cite{liu2025properties}, because the two notions of exactness differ.
That result concerns a linear system that reproduces the dynamics on the whole state space, whereas JetEDMD gives the exact compression $\pi_m \mathcal{A}_F|_{V_m}$ of the generator.
This compression does not represent the dynamics globally; it carries exact local information, namely the Taylor coefficients of the Koopman eigenfunctions at $p$ up to order $m$.
The application in \Cref{sec:application} shows that this local information is nevertheless sufficient to locate, exactly or approximately, the other limit sets as singularities of the eigenfunctions.

\subsection{Role of the assumptions}\label{subsec:assumptions}

We have assumed a continuous-time dynamical system with a polynomial vector field.
These assumptions are used only to guarantee the inclusion $\mathcal{A}_F V_m \subset V_n$ through the condition $n \geq m + \deg F + \deg_k \partial$ in \Cref{prop:inclusion}; \Cref{thm:exactness} itself requires only the inclusion.
The key property is that, for a polynomial vector field in continuous time, the generator $\mathcal{A}_F$ raises the degree only additively, by $\deg F + \deg_k \partial$.
For discrete-time dynamical systems given by a polynomial map $f$, the Koopman operator acts by composition, and the degree of a polynomial grows multiplicatively, from $m$ to at most $m \deg f$.
Even in this case, an exact regime exists for the exponential kernel centered at the fixed point, as shown in \Cref{supp:discrete} of the supplementary material.

These assumptions also lead to a practical limitation.
Our setting requires that the velocity $F(x)$ be available directly at the data points.
In many applications, however, only snapshots of the flow are available.
Even if $F$ is polynomial, the flow map is in general not polynomial, since it is obtained by integrating the vector field.
In this case, the discrete-time argument in \Cref{supp:discrete} has to be applied to the flow map.
Since the flow map is in general not polynomial, the inclusion is no longer guaranteed to hold for any finite $n$.
One might suggest first estimating the velocity from the snapshots, for instance by polynomial regression, and then applying the continuous-time argument.
This is a separate issue from the exactness of JetEDMD itself, and any error in the estimated velocity is not covered by our results.
It is nevertheless an important issue in practice, and relaxing the requirement of direct access to $F$ should be addressed in future work.

\subsection{Relation to EDMD and analytic EDMD}\label{subsec:analytic_edmd}

JetEDMD reduces to EDMD when $n = m$, and corresponds to analytic EDMD~\cite{mauroy2026analytic} in the limit $n \to \infty$.
In this limit, the condition $r_n \leq N$ for exactness fails, since $r_n$ grows without bound while the number of samples $N$ is fixed.
Hence, the argument of this paper does not apply to analytic EDMD.
This does not mean that analytic EDMD has no exact regime.
For suitably chosen dynamical systems, an exact regime may well exist.
Moreover, asymptotic consistency holds for both JetEDMD~\cite{ishikawa2025koopman} and analytic EDMD~\cite{mauroy2026analytic}.
Numerical comparisons of the two methods for two of the examples of this paper are given in \Cref{supp:figures} of the supplementary material.
In particular, \Cref{fig:supp_N_vs_error_analytic} adds the results of analytic EDMD to \Cref{fig:N_vs_error}.
The two methods are therefore expected to play complementary roles depending on the situation, and a systematic comparison between them is an important future direction.

\subsection{Limitations of the application to Pad\'e approximation}\label{subsec:pade_limitations}

Several aspects of the application in \Cref{sec:application} are beyond the scope of this paper.

First, how accurate the Taylor coefficients must be, or how much error can be tolerated, for Pad\'e approximation to recover the eigenfunction may be characterized analytically by arguments from complex analysis \cite{trefethen2020quantifying}.
We have not pursued this question here.

Second, Pad\'e approximation leaves freedom in how the degrees of $P$ and $Q$ are allocated.
Since it is not known in general which allocation suits a given eigenfunction, this choice must be adjusted case by case.
In modern implementations, such as robust Pad\'e approximation~\cite{gonnet2013robust}, the coefficients of $P$ and $Q$ are determined from the Taylor coefficients through a linear problem, and treating this problem with a suitable optimization method should yield more robust results.
We have not explored this direction either.

Third, Pad\'e approximation is defined for functions of a single complex variable.
Multivariate extensions~\cite{cuyt1999how} have been proposed, but no standard definition seems to be established.
In this paper, we drew radial lines from the equilibrium and regarded a function on $\R^{d}$ as a family of functions on $\R$, thereby reducing the computation of singularities to one-dimensional Pad\'e approximation.
This procedure detects only the first singularity on each ray, so it applies to invariant sets that every ray from the equilibrium meets, and not to sets with a more complicated geometry such as chaotic attractors.
Applying genuinely multivariate Pad\'e approximation directly is left for future work.

Finally, the limit cycle of the van der Pol oscillator is known not to be an algebraic curve~\cite{odani1995limit}.
It therefore cannot be the singular set of a rational function, so the corresponding eigenfunctions are not rational and cannot be recovered exactly by Pad\'e approximation from finitely many Taylor coefficients.
This does not prevent approximation, however.
Since the quality of the approximation presupposes reasonably accurate coefficients, the exactness of JetEDMD remains effective in this case as well.

\subsection{Singular sets and invariant measures}\label{subsec:invariant_measure}

The singular sets obtained by Pad\'e approximation are expected to correspond to Lyapunov densities~\cite{rantzer2001dual}, a notion dual to Lyapunov functions, which one seeks to compute with the Perron--Frobenius operator in Koopman analysis~\cite{vaidya2008lyapunov}.
Lyapunov densities and the eigenfunctions of the Perron--Frobenius operator are closely related to invariant measures and their densities.
A naive way to compute invariant densities is Ulam's method~\cite{ulam1960collection, li1976finite}.
EDMD with indicator functions as the dictionary reduces to Ulam's method~\cite{klus2016numerical}.
In a kernel-based approach, an invariant measure is naturally represented by its kernel mean embedding~\cite{muandet2017kernel}.
For the Gaussian kernel, the embedding is the measure blurred by the kernel.
For the exponential kernel, the embedding is instead a Laplace-type transform of the measure.
Recovering the measure then requires inverting the Laplace transform, which is ill-posed~\cite{epstein2008bad}.
This calls for a separate treatment, such as the moment-based computation of invariant measures~\cite{korda2021convex, magron2019semidefinite}.
In contrast, the identification of functions diverging on the singular set by JetEDMD and Pad\'e approximation works in the same way even with the exponential kernel, which is not translation invariant.
An example for the van der Pol oscillator with the exponential kernel is shown in \Cref{fig:supp_vdp_exp} of the supplementary material.

\subsection{Outlook: filtrations compatible with the dynamics}\label{subsec:outlook}

We believe that the inclusion $\mathcal{A}_F V_m \subset V_n$ deserves attention as a key property in the study of the EDMD family.
Abstractly, the subspaces $\{V_m\}_{m \in \N}$ form a filtration of the RKHS $H_k$ determined by the positive definite kernel $k$, and what matters for exactness is that this filtration is compatible with the dynamics $F$.
In the framework of JetEDMD, this compatibility holds because the generator of a continuous-time polynomial vector field raises the degree only by a finite amount.
Developing this observation may enlarge the class of dynamical systems that can be handled exactly, which is the natural next step of this work.

\section{Conclusion}\label{sec:conclusion}

In this paper, we studied when finite-dimensional approximations of the Koopman operator become exact with finitely many samples.
For classical EDMD with the dictionary of all monomials up to a given degree, such exactness was known only for continuous-time affine dynamical systems.
We showed that, for suitable kernels, JetEDMD is exact for every continuous-time polynomial vector field with an equilibrium point once $n \geq m + \deg F + \deg_k \partial$ and $r_n \leq N$, thereby substantially enlarging the class of dynamical systems that can be handled exactly.
The key to this extension is the relaxation of the invariance $\mathcal{A}_F V_m \subset V_m$ to the inclusion $\mathcal{A}_F V_m \subset V_n$, which provides one example of a structure under which the range of exactness can be enlarged.
As an application, we demonstrated that exact Taylor coefficients enable the recovery of singularities of Koopman eigenfunctions on the attractor by Pad\'e approximation.

Much of the research on the EDMD family has focused on asymptotic behavior in the limit of infinitely many data.
In parallel with this line of research, we expect this work to serve as a starting point for exploring how far exactness with finitely many data can be extended.

\section*{Acknowledgments}
This work was partially supported by JSPS Research Fellowship for Young Scientists Grant Number JP25KJ0990, JST ACT-X Grant Number JPMJAX24CT, JSPS KAKENHI Grant Numbers JP23K03174, JP24K06771, JP24K16950, JP24K21316, JP25K24909, and JP25K24910, and JST CREST Grant Numbers JPMJCR24Q1 and JPMJCR24Q6.

\bibliographystyle{plain}
\bibliography{references}

\begin{thebibliography}{10}

\bibitem{aronszajn1950theory}
N.~Aronszajn.
\newblock Theory of {Reproducing} {Kernels}.
\newblock {\em Transactions of the American Mathematical Society}, 68(3):337--404, 1950.

\bibitem{baker1996pade}
George~A. Baker and Peter Graves-Morris.
\newblock {\em Padé {Approximants}}.
\newblock Encyclopedia of {Mathematics} and its {Applications}. Cambridge University Press, Cambridge, 2 edition, 1996.

\bibitem{brunton2016koopman}
Steven~L. Brunton, Bingni~W. Brunton, Joshua~L. Proctor, and J.~Nathan Kutz.
\newblock Koopman {Invariant} {Subspaces} and {Finite} {Linear} {Representations} of {Nonlinear} {Dynamical} {Systems} for {Control}.
\newblock {\em PLOS ONE}, 11(2):e0150171, February 2016.

\bibitem{brunton2022modern}
Steven~L. Brunton, Marko Budišić, Eurika Kaiser, and J.~Nathan Kutz.
\newblock Modern {Koopman} {Theory} for {Dynamical} {Systems}.
\newblock {\em SIAM Review}, 64(2):229--340, May 2022.

\bibitem{budisic2012applied}
Marko Budišić, Ryan Mohr, and Igor Mezić.
\newblock Applied {Koopmanism}.
\newblock {\em Chaos: An Interdisciplinary Journal of Nonlinear Science}, 22(4):047510, December 2012.

\bibitem{busam2009complex}
Rolf Busam and Eberhard Freitag.
\newblock {\em Complex {Analysis}}.
\newblock Springer, Berlin, Heidelberg, 2009.

\bibitem{cuyt1999how}
Annie Cuyt.
\newblock How well can the concept of {Padé} approximant be generalized to the multivariate case?
\newblock {\em Journal of Computational and Applied Mathematics}, 105(1):25--50, May 1999.

\bibitem{epstein2008bad}
Charles~L. Epstein and John Schotland.
\newblock The {Bad} {Truth} about {Laplace}'s {Transform}.
\newblock {\em SIAM Review}, 50(3):504--520, January 2008.

\bibitem{gonnet2013robust}
Pedro Gonnet, Stefan Güttel, and Lloyd~N. Trefethen.
\newblock Robust {Padé} {Approximation} via {SVD}.
\newblock {\em SIAM Review}, 55(1):101--117, January 2013.

\bibitem{haseli2023generalizing}
Masih Haseli and Jorge Cortés.
\newblock Generalizing dynamic mode decomposition: {Balancing} accuracy and expressiveness in {Koopman} approximations.
\newblock {\em Automatica}, 153:111001, July 2023.

\bibitem{hirsch1974differential}
Morris~W. Hirsch and Stephen Smale.
\newblock {\em Differential {Equations}, {Dynamical} {Systems}, and {Linear} {Algebra}}.
\newblock Academic Press, New York, 1974.

\bibitem{ikeda2022boundedness}
Masahiro Ikeda, Isao Ishikawa, and Yoshihiro Sawano.
\newblock Boundedness of composition operators on reproducing kernel {Hilbert} spaces with analytic positive definite functions.
\newblock {\em Journal of Mathematical Analysis and Applications}, 511(1):126048, July 2022.

\bibitem{ishikawa2025koopman}
Isao Ishikawa, Yuka Hashimoto, Masahiro Ikeda, and Yoshinobu Kawahara.
\newblock Koopman operators with intrinsic observables in rigged reproducing kernel {Hilbert} spaces.
\newblock {\em Nonlinearity}, 38(11):115022, January 2025.

\bibitem{kaiser2021datadriven}
Eurika Kaiser, J~Nathan Kutz, and Steven~L Brunton.
\newblock Data-driven discovery of {Koopman} eigenfunctions for control.
\newblock {\em Machine Learning: Science and Technology}, 2(3):035023, June 2021.

\bibitem{klus2016numerical}
Stefan Klus, Péter Koltai, and Christof Schütte.
\newblock On the numerical approximation of the {Perron}-{Frobenius} and {Koopman} operator.
\newblock {\em Journal of Computational Dynamics}, 3(1):51--79, 2016.

\bibitem{klus2020datadriven}
Stefan Klus, Feliks Nüske, Sebastian Peitz, Jan-Hendrik Niemann, Cecilia Clementi, and Christof Schütte.
\newblock Data-driven approximation of the {Koopman} generator: {Model} reduction, system identification, and control.
\newblock {\em Physica D: Nonlinear Phenomena}, 406:132416, May 2020.

\bibitem{koopman1931hamiltonian}
B.~O. Koopman.
\newblock Hamiltonian {Systems} and {Transformation} in {Hilbert} {Space}.
\newblock {\em Proceedings of the National Academy of Sciences}, 17(5):315--318, May 1931.

\bibitem{korda2021convex}
Milan Korda, Didier Henrion, and Igor Mezić.
\newblock Convex {Computation} of {Extremal} {Invariant} {Measures} of {Nonlinear} {Dynamical} {Systems} and {Markov} {Processes}.
\newblock {\em Journal of Nonlinear Science}, 31(1):14, January 2021.

\bibitem{korda2018linear}
Milan Korda and Igor Mezić.
\newblock Linear predictors for nonlinear dynamical systems: {Koopman} operator meets model predictive control.
\newblock {\em Automatica}, 93:149--160, July 2018.

\bibitem{korda2018convergence}
Milan Korda and Igor Mezić.
\newblock On {Convergence} of {Extended} {Dynamic} {Mode} {Decomposition} to the {Koopman} {Operator}.
\newblock {\em Journal of Nonlinear Science}, 28(2):687--710, April 2018.

\bibitem{lasota1994chaos}
Andrzej Lasota and Michael~C. Mackey.
\newblock {\em Chaos, {Fractals}, and {Noise}}, volume~97 of {\em Applied {Mathematical} {Sciences}}.
\newblock Springer, New York, NY, 1994.

\bibitem{li1976finite}
Tien-Yien Li.
\newblock Finite approximation for the {Frobenius}-{Perron} operator. {A} solution to {Ulam}'s conjecture.
\newblock {\em Journal of Approximation Theory}, 17(2):177--186, June 1976.

\bibitem{liu2025properties}
Zexiang Liu, Necmiye Ozay, and Eduardo~D. Sontag.
\newblock Properties of immersions for systems with multiple limit sets with implications to learning {Koopman} embeddings.
\newblock {\em Automatica}, 176:112226, June 2025.

\bibitem{magron2019semidefinite}
Victor Magron, Marcelo Forets, and Didier Henrion.
\newblock Semidefinite {Approximations} of {Invariant} {Measures} for {Polynomial} {Systems}.
\newblock {\em Discrete and Continuous Dynamical Systems - Series B}, 24(12):6745--6770, February 2019.

\bibitem{mauroy2026analytic}
Alexandre Mauroy and Igor Mezić.
\newblock Analytic {Extended} {Dynamic} {Mode} {Decomposition}.
\newblock {\em SIAM Journal on Applied Dynamical Systems}, 25(2):1183--1206, June 2026.

\bibitem{mauroy2020koopman}
Alexandre Mauroy, Igor Mezić, and Yoshihiko Susuki, editors.
\newblock {\em The {Koopman} {Operator} in {Systems} and {Control}: {Concepts}, {Methodologies}, and {Applications}}, volume 484 of {\em Lecture {Notes} in {Control} and {Information} {Sciences}}.
\newblock Springer International Publishing, Cham, 2020.

\bibitem{muandet2017kernel}
Krikamol Muandet, Kenji Fukumizu, Bharath Sriperumbudur, and Bernhard Schölkopf.
\newblock Kernel {Mean} {Embedding} of {Distributions}: {A} {Review} and {Beyond}.
\newblock {\em Foundations and Trends® in Machine Learning}, 10(1-2):1--141, June 2017.

\bibitem{odani1995limit}
K.~Odani.
\newblock The {Limit} {Cycle} of the van der {Pol} {Equation} {Is} {Not} {Algebraic}.
\newblock {\em Journal of Differential Equations}, 115(1):146--152, January 1995.

\bibitem{rantzer2001dual}
Anders Rantzer.
\newblock A dual to {Lyapunov}'s stability theorem.
\newblock {\em Systems \& Control Letters}, 42(3):161--168, March 2001.

\bibitem{steinwart2008support}
Ingo Steinwart and Andreas Christmann.
\newblock {\em Support {Vector} {Machines}}.
\newblock Information {Science} and {Statistics}. Springer, New York, NY, 2008.

\bibitem{strogatz2018nonlinear}
Steven~H. Strogatz.
\newblock {\em Nonlinear {Dynamics} and {Chaos}: {With} {Applications} to {Physics}, {Biology}, {Chemistry}, and {Engineering}}.
\newblock CRC Press, Boca Raton, 2 edition, May 2018.

\bibitem{trefethen2020quantifying}
Lloyd~N. Trefethen.
\newblock Quantifying the ill-conditioning of analytic continuation.
\newblock {\em BIT Numerical Mathematics}, 60(4):901--915, December 2020.

\bibitem{ulam1960collection}
Stanislaw~M. Ulam.
\newblock {\em A {Collection} of {Mathematical} {Problems}}.
\newblock Interscience Publishers, 1960.

\bibitem{vaidya2008lyapunov}
Umesh Vaidya and Prashant~G. Mehta.
\newblock Lyapunov {Measure} for {Almost} {Everywhere} {Stability}.
\newblock {\em IEEE Transactions on Automatic Control}, 53(1):307--323, February 2008.

\bibitem{williams2015data}
Matthew~O. Williams, Ioannis~G. Kevrekidis, and Clarence~W. Rowley.
\newblock A {Data}–{Driven} {Approximation} of the {Koopman} {Operator}: {Extending} {Dynamic} {Mode} {Decomposition}.
\newblock {\em Journal of Nonlinear Science}, 25(6):1307--1346, December 2015.

\end{thebibliography}

\clearpage
\appendix
\renewcommand{\thesection}{S\arabic{section}}
\setcounter{section}{0}
\renewcommand{\thefigure}{S\arabic{figure}}
\setcounter{figure}{0}
\renewcommand{\thetable}{S\arabic{table}}
\setcounter{table}{0}

\begin{center}
    {\Large\bfseries Supplementary Material}
\end{center}

\section{Error metrics}\label{supp:metrics}

In \Cref{fig:N_vs_error}, we evaluate the estimates with the three error metrics introduced for analytic EDMD in~\cite{mauroy2026analytic}, adapted to continuous-time dynamical systems.
Let $\lambda_1, \dots, \lambda_d$ be the eigenvalues of the Jacobian of $F$ at the equilibrium $p$.
For $r \in \N$, the exact eigenvalues of order $r$ are
\begin{equation}
    \sigma_r := \Big\{ \sum_{j=1}^{d} \alpha_j \lambda_j \ \Big|\ \alpha \in \N^{d},\ |\alpha| = r \Big\},
    \label{eq:supp_sigma_r}
\end{equation}
and the exact spectrum is $\sigma := \bigcup_{r \geq 0} \sigma_r$.
Let $S_c$ denote the set of eigenvalues of the estimated matrix.

\paragraph{Estimated spectrum accuracy (ESA).}
The accuracy of the computed eigenvalues of order $r$ is measured by
\begin{equation}
    \mathrm{ESA}_r := \max_{\lambda \in \sigma_r} \min_{\hat{\lambda} \in S_c} |\hat{\lambda} - \lambda|,
    \label{eq:supp_esa}
\end{equation}
the largest distance from an exact eigenvalue of order $r$ to the nearest computed eigenvalue.
In \Cref{fig:N_vs_error}(a), we report $\mathrm{ESA}_1$.

\paragraph{Spectral pollution measure (SPM).}
Spurious eigenvalues are detected by
\begin{equation}
    \mathrm{SPM} := \frac{1}{\# S_c} \sum_{\hat{\lambda} \in S_c} \min_{\lambda \in \sigma} |\hat{\lambda} - \lambda|,
    \label{eq:supp_spm}
\end{equation}
the average distance from the computed eigenvalues to the exact spectrum, where $\# S_c$ is the number of computed eigenvalues.
In \Cref{fig:N_vs_error}(b), the set $\sigma$ is replaced by the eigenvalues of the exact matrix $\mathbf{A}_m$, namely $k \lambda_1$ for $k = 0, \dots, m$.

\paragraph{Estimated eigenfunction accuracy (EFA).}
Let $\hat{\phi}_\lambda$ be the estimated eigenfunction associated with the computed eigenvalue $\lambda$ closest to $\lambda_1$, which approximates the eigenfunction that is analytic at $p$ and whose differential at $p$ does not vanish, and let $\varphi^{\Delta t}$ be the flow at time $\Delta t$.
For test points $x_1, \dots, x_{M_{\mathrm{test}}}$, the accuracy of $\hat{\phi}_\lambda$ is measured by
\begin{equation}
    \mathrm{EFA} := \frac{1}{M_{\mathrm{test}}} \sum_{k=1}^{M_{\mathrm{test}}} \frac{\big| \hat{\phi}_\lambda(\varphi^{\Delta t}(x_k)) / \hat{\phi}_\lambda(x_k) - e^{\lambda \Delta t} \big|}{|e^{\lambda \Delta t}|},
    \label{eq:supp_efa}
\end{equation}
which vanishes for an exact eigenfunction.
In \Cref{fig:N_vs_error}(c), we use $\Delta t = 0.5$ and $M_{\mathrm{test}} = 50$ test points drawn uniformly from $[p - 0.3, p + 0.3]$ and fixed throughout.
Even for the exact matrix $\mathbf{A}_m$, EFA does not vanish, since the eigenfunction is truncated at order $m$.
In the setting of \Cref{fig:N_vs_error}, its value for $\mathbf{A}_m$ is approximately $8.6 \times 10^{-5}$ for the Gaussian kernel and $5.3 \times 10^{-5}$ for the exponential kernel, which are the constant values reached by JetEDMD in panel (c).

\section{Relation to the error analysis of the original JetEDMD}\label{supp:error_analysis}

The proof of \Cref{thm:exactness} uses the inclusion $\mathcal{A}_F V_m \subset V_n$ only in its last step.
Without the inclusion, the same argument yields the following error bound.
\begin{proposition}[Refined error bound]\label{prop:refined_bound}
Suppose that $m \leq n$, \Cref{as:domain} holds, and $r_n \leq N$ with the data points in general position, i.e., $\bm{\Psi}_{n,N}$ has full row rank.
Then
\begin{equation}
    \big\| \widehat{\mathbf{A}}_{m,n,N} - \mathbf{A}_m \big\|_F \leq \frac{\sqrt{r_m}\, \|\mathcal{E}_{p,n}\|_{\ell^2(X)}}{\sigma_{\min}(\bm{\Psi}_{n,N})}\, \delta_m(n),
    \label{eq:refined_bound}
\end{equation}
where $\sigma_{\min}$ denotes the smallest singular value,
\begin{equation}
    \|\mathcal{E}_{p,n}\|_{\ell^2(X)}^2 := \sum_{\ell=1}^{N} \big\| (I - \pi_n) k(x^{(\ell)}, \cdot) \big\|_{H_k}^2,
    \label{eq:truncation_error}
\end{equation}
and $\delta_m(n)$ is the closure defect
\begin{equation}
    \delta_m(n) := \max_{j \leq r_m} \big\| (I - \pi_n) \mathcal{A}_F v_j \big\|_{H_k}.
    \label{eq:closure_defect}
\end{equation}
\end{proposition}
\begin{proof}
The derivation of \eqref{eq:difference_closure} in the proof of \Cref{thm:exactness} uses only \Cref{as:domain} and the full row rank of $\bm{\Psi}_{n,N}$, and hence \eqref{eq:difference_closure} holds here as well.
Since $I - \pi_n$ is an orthogonal projection, we have $I - \pi_n = (I - \pi_n)^2$, and one of the two factors can be moved back to the side of $u_i$ by self-adjointness:
\begin{equation}
    (\widehat{\mathbf{A}}_{m,n,N})_{ij} - (\mathbf{A}_m)_{ij} = \langle (I - \pi_n) \mathcal{A}_F v_j, (I - \pi_n) u_i \rangle_{H_k}.
    \label{eq:difference_both}
\end{equation}
Inserting the definition \eqref{eq:ui} of $u_i$, we obtain
\begin{equation}
    (\widehat{\mathbf{A}}_{m,n,N})_{ij} - (\mathbf{A}_m)_{ij} = \sum_{\ell=1}^{N} \big( \bm{\Psi}_{m,N} \mathbf{G}_{n,N}^{+} \big)_{i\ell}\, \big\langle (I - \pi_n) \mathcal{A}_F v_j, (I - \pi_n) k(x^{(\ell)}, \cdot) \big\rangle_{H_k}.
    \label{eq:difference_sum}
\end{equation}
The right-hand side is the $(i,j)$ entry of a matrix product, that is,
\begin{equation}
    \widehat{\mathbf{A}}_{m,n,N} - \mathbf{A}_m = \big( \bm{\Psi}_{m,N} \mathbf{G}_{n,N}^{+} \big)\, \mathbf{B},
    \label{eq:error_product}
\end{equation}
where $\mathbf{B} \in \R^{N \times r_m}$ is defined by $\mathbf{B}_{\ell j} := \big\langle (I - \pi_n) \mathcal{A}_F v_j, (I - \pi_n) k(x^{(\ell)}, \cdot) \big\rangle_{H_k}$.
The matrix $\bm{\Psi}_{m,N} \mathbf{G}_{n,N}^{+}$ consists of the first $r_m$ rows of $\bm{\Psi}_{n,N} \mathbf{G}_{n,N}^{+} = (\bm{\Psi}_{n,N}^\top)^{+}$, whose operator norm is $1 / \sigma_{\min}(\bm{\Psi}_{n,N})$ under full row rank; its operator norm is therefore at most $1 / \sigma_{\min}(\bm{\Psi}_{n,N})$.
Hence, by the inequality $\| \mathbf{M} \mathbf{B} \|_F \leq \| \mathbf{M} \|_{\mathrm{op}} \| \mathbf{B} \|_F$ for matrix products,
\begin{equation}
    \big\| \widehat{\mathbf{A}}_{m,n,N} - \mathbf{A}_m \big\|_F
    \leq \big\| \bm{\Psi}_{m,N} \mathbf{G}_{n,N}^{+} \big\|_{\mathrm{op}}\, \| \mathbf{B} \|_F
    \leq \frac{1}{\sigma_{\min}(\bm{\Psi}_{n,N})}\, \| \mathbf{B} \|_F.
    \label{eq:error_op_bound}
\end{equation}
By the Cauchy--Schwarz inequality in $H_k$ and the definitions \eqref{eq:truncation_error} and \eqref{eq:closure_defect},
\begin{equation}
    \| \mathbf{B} \|_F^2
    \leq \sum_{j=1}^{r_m} \big\| (I - \pi_n) \mathcal{A}_F v_j \big\|_{H_k}^2 \sum_{\ell=1}^{N} \big\| (I - \pi_n) k(x^{(\ell)}, \cdot) \big\|_{H_k}^2
    \leq r_m\, \delta_m(n)^2\, \|\mathcal{E}_{p,n}\|_{\ell^2(X)}^2.
    \label{eq:B_bound}
\end{equation}
Combining \eqref{eq:error_op_bound} and \eqref{eq:B_bound}, we obtain \eqref{eq:refined_bound}.
\end{proof}
Since $\delta_m(n) = 0$ if and only if $\mathcal{A}_F V_m \subset V_n$, the bound \eqref{eq:refined_bound} contains \Cref{thm:exactness} as a special case.

We compare this bound with that of the original work.
In our notation, and for the orthonormal basis $\{v_i\}$, the bound of~\cite{ishikawa2025koopman} (Theorem~5.9 in the arXiv version) reads
\begin{equation}
    \big\| \widehat{\mathbf{A}}_{m,n,N} - \mathbf{A}_m \big\|_F
    \leq \big\| \mathcal{A}_F|_{V_m} \big\|_{\mathrm{op}}\, \big\| \bm{\Psi}_{m,N} \mathbf{G}_{n,N}^{+} \big\|_{\mathrm{op}}\, \|\mathcal{E}_{p,n}\|_{\ell^2(X)}.
    \label{eq:original_bound}
\end{equation}
Both analyses rely on the full row rank of $\bm{\Psi}_{n,N}$ in the same way, and both bounds contain the truncation error $\|\mathcal{E}_{p,n}\|_{\ell^2(X)}$ of the kernel.
The difference lies in the treatment of the residual: in~\cite{ishikawa2025koopman}, the projection $I - \pi_n$ is applied only on the side of the kernel, and the generator enters through the operator norm of $\mathcal{A}_F|_{V_m}$, which in general does not vanish even if $\mathcal{A}_F V_m \subset V_n$.
By keeping $I - \pi_n$ on the side of $\mathcal{A}_F v_j$ as well, as in \eqref{eq:difference_both}, this factor is replaced by the closure defect $\delta_m(n)$, up to the factor $\sqrt{r_m}$, and the exact regime becomes visible.

\section{Discrete-time dynamical systems}\label{supp:discrete}

The argument of the main text carries over to discrete-time dynamical systems, with the generator $\mathcal{A}_F$ replaced by the Koopman operator.
We consider a discrete-time dynamical system on $\R^{d}$ given by a smooth map $f\colon \R^{d} \to \R^{d}$,
\begin{equation}
    x_{t+1} = f(x_t), \qquad t \in \N,
    \label{eq:discrete_system}
\end{equation}
with a fixed point $p \in \R^{d}$, i.e., $f(p) = p$.
The Koopman operator associated with $f$ is the composition operator
\begin{equation}
    \mathcal{K}_f\colon C^\infty(\R^{d}) \to C^\infty(\R^{d}), \qquad \mathcal{K}_f\, g := g \circ f.
    \label{eq:koopman_operator}
\end{equation}

\paragraph{Finite-dimensional approximation and its estimator.}
Let $V_m$, $\{v_i\}_{i=1}^{\infty}$, and $\pi_m$ be as in \Cref{subsec:jetedmd}, with $p$ the fixed point of $f$.
In place of \Cref{as:domain}, we assume that $\mathcal{K}_f V_m \subset H_k$.
The target of estimation is the representation matrix $\mathbf{K}_m \in \R^{r_m \times r_m}$ of $\pi_m \mathcal{K}_f|_{V_m}$, i.e.,
\begin{equation}
    (\mathbf{K}_m)_{ij} := \langle \pi_m \mathcal{K}_f v_j, v_i \rangle_{H_k} = \langle \mathcal{K}_f v_j, v_i \rangle_{H_k}, \qquad i, j = 1, \dots, r_m.
    \label{eq:K_entries}
\end{equation}
Suppose that $N$ pairs $\{(x^{(\ell)}, y^{(\ell)})\}_{\ell=1}^{N}$ with $y^{(\ell)} = f(x^{(\ell)})$ are given.
We define $\bm{\Psi}_{n,N}$ and $\mathbf{G}_{n,N}$ by \eqref{eq:Psi} and \eqref{eq:gram} as before, and replace \eqref{eq:Psi_prime} by
\begin{equation}
    (\bm{\Psi}'_{n,N})_{i\ell} := (\mathcal{K}_f v_i)(x^{(\ell)}) = v_i(y^{(\ell)}),
    \label{eq:Psi_prime_discrete}
\end{equation}
which is computable from the data.
With this definition of $\bm{\Psi}'_{m,N}$, the estimator has the same form as \eqref{eq:estimator}:
\begin{equation}
    \widehat{\mathbf{K}}_{m,n,N} := \bm{\Psi}_{m,N}\, \mathbf{G}_{n,N}^{+}\, \bm{\Psi}'^{\top}_{m,N}.
    \label{eq:estimator_discrete}
\end{equation}

\paragraph{Exactness.}
The only change in the condition for exactness is that the inclusion is now stated for $\mathcal{K}_f$ instead of $\mathcal{A}_F$.
\begin{theorem}[Finite-data exactness in discrete time]\label{thm:exactness_discrete}
Let $m \leq n$ and $r_n \leq N$, and suppose that the data points are in general position, i.e., $\bm{\Psi}_{n,N}$ has full row rank.
If
\begin{equation}
    \mathcal{K}_f V_m \subset V_n,
    \label{eq:inclusion_discrete}
\end{equation}
then $\widehat{\mathbf{K}}_{m,n,N} = \mathbf{K}_m$.
\end{theorem}
\begin{proof}
In the proof of \Cref{thm:exactness}, the generator enters only through the functions $\mathcal{A}_F v_j \in H_k$ and their values at the data points.
By \eqref{eq:K_entries} and \eqref{eq:Psi_prime_discrete}, the same proof applies with $\mathcal{A}_F v_j$ replaced by $\mathcal{K}_f v_j$ and \eqref{eq:inclusion} replaced by \eqref{eq:inclusion_discrete}.
\end{proof}

\paragraph{Polynomial maps.}
As in \Cref{prop:inclusion}, the inclusion \eqref{eq:inclusion_discrete} holds for polynomial systems.
The degree, however, now grows multiplicatively, and the condition on the kernel is more restrictive.
We write $\deg f := \max_i \deg f_i$ for a map $f$ whose components $f_i$ are polynomials.
\begin{proposition}[Inclusion for polynomial discrete-time dynamical systems]\label{prop:inclusion_discrete}
Suppose that each component of $f$ is a polynomial, and let $k$ be the exponential kernel \eqref{eq:exponential_kernel} centered at $b = p$.
If $n \geq m \deg f$, then $\mathcal{K}_f V_m \subset V_n$.
\end{proposition}
\begin{proof}
By \Cref{ex:kernels}, $V_j = \mathcal{P}_j$ for all $j \in \N$.
If $q \in \mathcal{P}_m$, then $\mathcal{K}_f q = q \circ f$ is a polynomial of degree at most $m \deg f$, and hence belongs to $\mathcal{P}_n = V_n$.
\end{proof}
Combining \Cref{thm:exactness_discrete} and \Cref{prop:inclusion_discrete}, we obtain the counterpart of \Cref{cor:polynomial}.
\begin{corollary}[Exactness for polynomial discrete-time dynamical systems]\label{cor:polynomial_discrete}
Let $m \leq n$, and suppose that each component of $f$ is a polynomial and that $k$ is the exponential kernel centered at $p$.
If $n \geq m \deg f$ and $r_n \leq N$ with the data points in general position, then $\widehat{\mathbf{K}}_{m,n,N} = \mathbf{K}_m$.
\end{corollary}
\begin{rmk}
In contrast to the continuous-time case, the Gaussian kernel is not covered by \Cref{prop:inclusion_discrete}.
For the Gaussian kernel, $V_n = \{ q\, k(p, \cdot) \mid q \in \mathcal{P}_n \}$ with $k(p, y) = e^{-|y - p|^2 / (2 \sigma^2)}$, and $\mathcal{K}_f$ maps $k(p, \cdot) \in V_0$ to $k(p, f(\cdot))$.
For a polynomial map $f$, this function belongs to some $V_n$ only if the ratio $k(p, f(x)) / k(p, x) = e^{(|x - p|^2 - |f(x) - p|^2) / (2 \sigma^2)}$ is a polynomial, that is, only if $|f(x) - p|^2 - |x - p|^2$ is constant.
Since $f(p) = p$, this means that $|f(x) - p| = |x - p|$ for all $x \in \R^{d}$.
Differentiation multiplies $k(p, \cdot)$ by a polynomial and thus preserves this factor, whereas composition with $f$ changes the exponent itself.
\end{rmk}

\section{Details of Pad\'e approximation}\label{supp:pade}

We describe the procedure used for the two-dimensional examples in \Cref{sec:application} (\Cref{fig:hopf,fig:vdp}), where $p = 0$ and the kernel is the Gaussian kernel.
The same procedure is applied to the estimates of EDMD and JetEDMD and to the exact matrix $\mathbf{A}_m$.
The one-dimensional example (\Cref{fig:edmd_vs_jet}) is described at the end of this section.

\paragraph{Taylor coefficients of the eigenfunction.}
Let $(a_\alpha)_{|\alpha| \leq m}$ be the eigenvector of the matrix for the eigenvalue closest to the target eigenvalue, expressed in the orthonormal basis
\begin{equation}
    v_\alpha(x) = \frac{x^\alpha}{\sigma^{|\alpha|} \sqrt{\alpha!}}\, e^{-|x|^2 / (2 \sigma^2)}, \qquad |\alpha| \leq m.
    \label{eq:supp_basis}
\end{equation}
The target eigenvalue is that of $\psi$, i.e., $\varepsilon + \mathrm{i}\omega$ for the Hopf normal form and $(1 + \mathrm{i}\sqrt{3})/2$ for the van der Pol oscillator, and the eigenvector is complex.
For EDMD, the eigenvector is computed by a standard eigenvalue solver.
For JetEDMD, it is computed recursively degree by degree, using that $\mathbf{A}_m$ is block triangular with respect to the degree $|\alpha|$: the part of degree $1$ is the null vector of the diagonal block of degree $1$ minus the target eigenvalue, computed by the singular value decomposition, and each part of higher degree is obtained by solving a complex linear system.
The Taylor polynomial $\hat{\psi}_m$ of the eigenfunction is obtained by multiplying the polynomial with coefficients $a_\alpha / (\sigma^{|\alpha|} \sqrt{\alpha!})$ by the Taylor series of $e^{-|x|^2 / (2 \sigma^2)}$ and truncating the product at order $m$.
We then form the product $\hat{\psi}_m \overline{\hat{\psi}_m}$, truncate it at order $m$, and denote its coefficients by $c_\alpha$.
The truncation is necessary because the terms of the product of order higher than $m$ lack the contributions of the terms of $\psi$ of order higher than $m$.
For the exact matrix $\mathbf{A}_m$, the $c_\alpha$ are thus the exact Taylor coefficients of $|\psi|^2$ up to order $m$.
They are normalized so that the coefficient of $x_1^2$ is $1$; the positions of the poles do not depend on this normalization.

\paragraph{Reduction to one variable.}
Along the ray in the direction $\theta$, the truncated expansion of $|\psi|^2$ is $\sum_{k=0}^{m} \gamma_k(\theta)\, r^k$ with
\begin{equation}
    \gamma_k(\theta) := \sum_{|\alpha| = k} c_\alpha \cos^{\alpha_1}\!\theta\, \sin^{\alpha_2}\!\theta.
    \label{eq:supp_ray}
\end{equation}
In both examples, $F$ is odd, and $|\psi|^2$ is even and vanishes at $p$.
Hence only the even orders $k \geq 2$ are used, and with $s := r^2$ the function $|\psi|^2$ along the ray is written as $s\, h(s)$, where
\begin{equation}
    h(s) = \sum_{j=0}^{m/2 - 1} h_j s^j, \qquad h_j := \gamma_{2j+2}(\theta).
    \label{eq:supp_h}
\end{equation}

\paragraph{Pad\'e approximation.}
We approximate $h$ by $P/Q$ with $\deg P \leq L$ and $\deg Q \leq M$, where all $m/2$ coefficients are used and the degrees are balanced:
\begin{equation}
    L := \Big\lfloor \frac{m/2 - 1}{2} \Big\rfloor, \qquad M := \frac{m}{2} - 1 - L.
    \label{eq:supp_degrees}
\end{equation}
This gives $(L, M) = (0, 1)$ for the Hopf normal form ($m = 4$) and $(L, M) = (3, 4)$ for the van der Pol oscillator ($m = 16$).
The function $|\psi|^2$ itself is then approximated by $s P(s) / Q(s)$, whose type is $[1/1]$ and $[4/4]$, respectively; for the Hopf normal form, this agrees with the type of the closed form~\eqref{eq:hopf_eigenfunction}.
Writing $P(s) = \sum_{k=0}^{L} P_k s^k$ and $Q(s) = \sum_{i=0}^{M} Q_i s^i$ with $Q_0 = 1$, the condition $Q(s) h(s) - P(s) = O(s^{L + M + 1})$ is equivalent to
\begin{align}
    \sum_{i=1}^{M} Q_i h_{k - i} &= -h_k, \qquad k = L + 1, \dots, L + M,
    \label{eq:supp_pade_Q}\\
    P_k &= \sum_{i=0}^{\min(k, M)} Q_i h_{k - i}, \qquad k = 0, \dots, L,
    \label{eq:supp_pade_P}
\end{align}
where $h_j := 0$ for $j < 0$.
We solve the linear system \eqref{eq:supp_pade_Q} in the least-squares sense by the singular value decomposition, and then compute $P$ from \eqref{eq:supp_pade_P}.

\paragraph{First pole on each ray.}
We use the $72$ directions $\theta_j = 2 \pi j / 72$, $j = 0, \dots, 71$.
On each ray, the first pole is determined from the roots of $Q$ as follows.
\begin{enumerate}
    \item We keep the roots $s_0$ that are numerically real, i.e., $|\operatorname{Im} s_0| < 10^{-8} \max(1, |s_0|)$, and have a positive real part.
    \item We discard a root $s_0$ if the numerator nearly vanishes there as well, i.e., if
    \begin{equation}
        |P(s_0)| \leq 10^{-6} \sum_{k=0}^{L} |P_k|\, s_0^k.
        \label{eq:supp_doublet}
    \end{equation}
    Such roots are spurious pole--zero pairs, known as Froissart doublets~\cite{gonnet2013robust}.
    \item Let $s_*$ be the smallest remaining root. The first pole on the ray is at the radius $\sqrt{s_*}$. If no root remains, no pole is drawn on this ray.
\end{enumerate}
The relative errors reported in \Cref{sec:application} are $|\sqrt{s_*} - R(\theta_j)| / R(\theta_j)$ over the rays on which a pole is found, where $R(\theta)$ is the radius of the limit cycle in the direction $\theta$.
For the Hopf normal form, $R(\theta) = \sqrt{\varepsilon}$; for the van der Pol oscillator, $R(\theta)$ is obtained by interpolating the limit cycle computed with the fourth-order Runge--Kutta method.

For the van der Pol oscillator, the exact Taylor coefficients yield no pole on the two rays $\theta = \pi/3$ and $4\pi/3$, on which the roots of $Q$ closest to the positive real axis form a complex conjugate pair with a small imaginary part; on the other $70$ rays, the relative error is $4.0 \times 10^{-3}$ in the median and $8.5 \times 10^{-3}$ at most.

\paragraph{Plots.}
Panels (a, d) of \Cref{fig:hopf,fig:vdp} show the polynomial with the coefficients $c_\alpha$.
Panels (b, c, e, f) of \Cref{fig:hopf,fig:vdp} are drawn on a $400 \times 400$ grid.
We compute $P$ and $Q$ for $1440$ equally spaced directions and evaluate $s P(s) / Q(s)$ with $s = |x|^2$ at each grid point $x$, using the direction nearest to that of $x$.
Negative values are displayed as zero in the color scale.
In panels (a, d), they occur only for EDMD, because the product truncated at order $m$ is not necessarily nonnegative; in panels (b, e), they also occur for JetEDMD, since the approximant changes its sign at a simple pole.

\paragraph{One-dimensional example.}
For $F(x) = x - x^3$ (\Cref{fig:edmd_vs_jet}), we first estimate the eigenfunction $\psi = x / \sqrt{1 - x^2}$ with eigenvalue $1$ and then form $|\psi|^2 = x^2 / (1 - x^2)$.
The Taylor coefficients of $\psi$ up to order $m$ are obtained as above from the eigenvector for the eigenvalue closest to $1$ and are normalized so that the coefficient of $x$ is $1$; they are kept complex if the eigenvalue is complex.
\Cref{fig:edmd_vs_jet}(a) shows the squared modulus $|\hat{\psi}_m(x)|^2$ of the resulting polynomial $\hat{\psi}_m$.
For \Cref{fig:edmd_vs_jet}(b), the product $\hat{\psi}_m \overline{\hat{\psi}_m}$ is truncated at order $m$, and Pad\'e approximation is applied to its even-order coefficients with $s = x^2$ in place of the rays.
For $m = 4$, we have $h(s) = h_0 + h_1 s$, where $h_0$ and $h_1$ are the coefficients of $x^2$ and $x^4$, and $(L, M) = (0, 1)$, which is the exact type of $h(s) = 1 / (1 - s)$.
The $N = 9$ sample points are drawn uniformly from $[-0.8, 0.8]$.
For JetEDMD, the pole is obtained at $x = \pm 1$ up to rounding errors.
For EDMD, the eigenvalues closest to $1$ are the complex conjugate pair $0.82 \pm 0.54 \mathrm{i}$; both give the same $|\hat{\psi}_m|^2$.
The resulting approximant has no pole on the real line.

\section{Additional figures}\label{supp:figures}

This section presents two additional figures that complement the numerical results of the main text.

\begin{figure}[H]
    \centering
    \adjustimage{width=\linewidth, trim=0 0 0 {0.06\height}, clip}{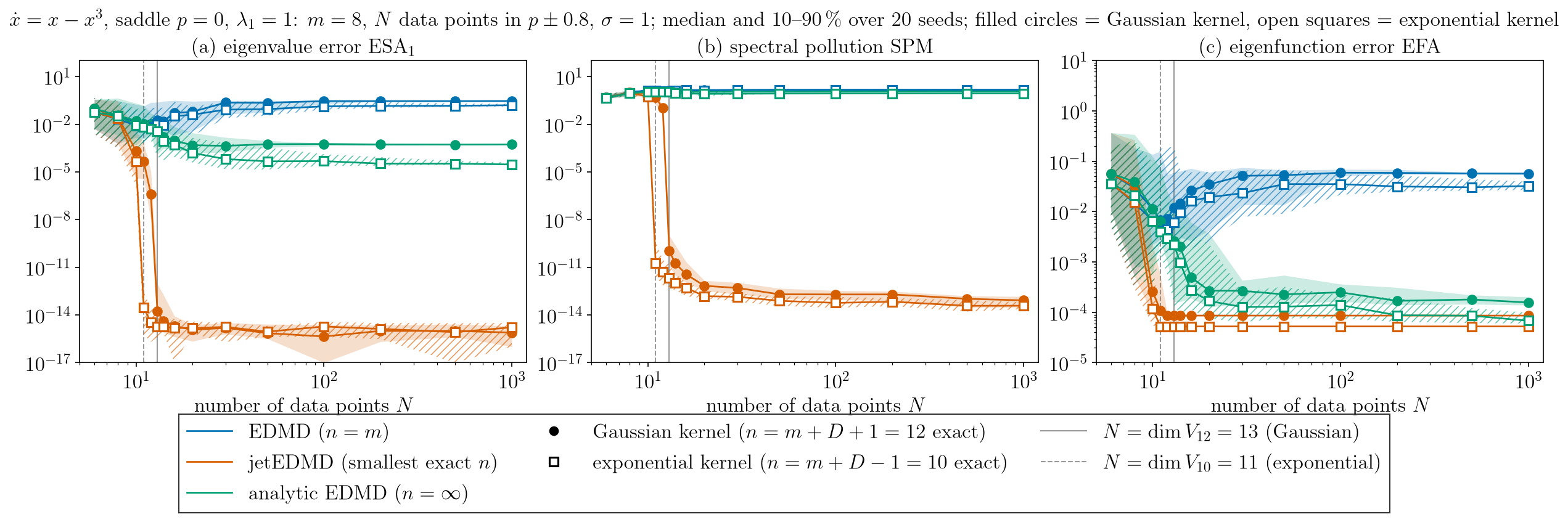}
    \caption{\Cref{fig:N_vs_error} with analytic EDMD (green) added.
    The setting, markers, and bands are as in \Cref{fig:N_vs_error}.
    (a) Error of the eigenvalue $\lambda_1$ (ESA$_1$).
    (b) Spectral pollution (SPM).
    (c) Eigenfunction error (EFA).
    The vertical lines mark $N = r_n$, i.e., $N = 13$ for the Gaussian kernel (solid) and $N = 11$ for the exponential kernel (dashed).}
    \label{fig:supp_N_vs_error_analytic}
\end{figure}

\paragraph{Comparison with analytic EDMD.}
\Cref{fig:supp_N_vs_error_analytic} adds analytic EDMD~\cite{mauroy2026analytic} to \Cref{fig:N_vs_error}.
The dynamical system, the samples, and the error metrics are the same as in \Cref{fig:N_vs_error} (see \Cref{supp:metrics}).
For analytic EDMD, the Gram matrix $\mathbf{G}_{n,N}$ in \eqref{eq:estimator} is replaced by the Gram matrix of the kernel itself at the data points, which corresponds to the limit $n \to \infty$ (\Cref{subsec:analytic_edmd}).
JetEDMD reaches the level of rounding errors exactly at $N = r_n$, as in \Cref{fig:N_vs_error}.
The threshold depends on the kernel, but the shape of the curves does not.
EDMD attains its smallest eigenvalue error around $N = 11$ and becomes worse as $N$ increases further.
For analytic EDMD, the eigenvalue error decreases as $N$ increases, down to about $5 \times 10^{-4}$ for the Gaussian kernel and $3 \times 10^{-5}$ for the exponential kernel at $N = 1000$.
Its eigenfunction error also decreases and comes close to the value for the exact matrix $\mathbf{A}_m$.
Its spectral pollution, however, stays around $1$ for both kernels.
This is consistent with \Cref{subsec:analytic_edmd}: the argument of this paper does not give an exact regime for analytic EDMD with finitely many samples.

\begin{figure}[H]
    \centering
    \adjustimage{width=\linewidth, trim={0.11\width} 0 {0.11\width} {0.022\height}, clip}{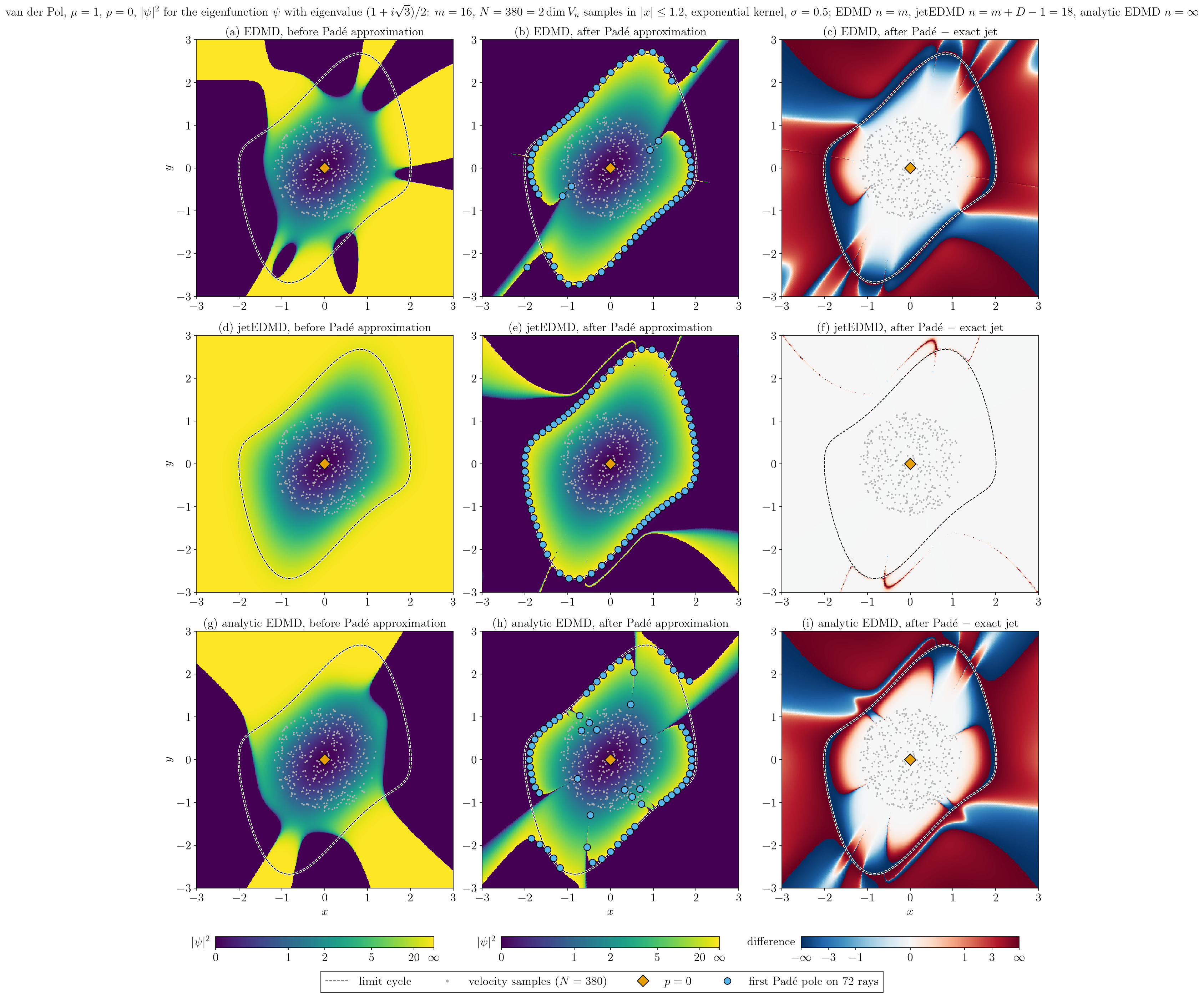}
    \caption{Van der Pol oscillator~\eqref{eq:vdp} with $\mu = 1$ and the exponential kernel centered at $p = 0$: $|\psi|^2$ for the eigenfunction $\psi$ with eigenvalue $(1 + \mathrm{i}\sqrt{3})/2$.
    All estimators use $m = 16$, $\sigma = 0.5$, and $N = 380 = 2 r_n$ velocity samples drawn uniformly from the disk $|x| \leq 1.2$ (grey dots).
    Top row: EDMD ($n = m$); middle row: JetEDMD ($n = m + \deg F + \deg_k \partial = 18$); bottom row: analytic EDMD.
    Left column: Taylor polynomials of $|\psi|^2$ of degree $m$.
    Middle column: Pad\'e approximants along $1440$ directions, with the first pole on each of $72$ rays (blue circles).
    Right column: difference from the Pad\'e approximant constructed from the exact Taylor coefficients.
    The dashed curve is the limit cycle, and the diamond marks $p$.
    In the left and middle columns, negative values are displayed as zero.}
    \label{fig:supp_vdp_exp}
\end{figure}

\paragraph{Van der Pol oscillator with the exponential kernel.}
\Cref{fig:supp_vdp_exp} repeats \Cref{fig:vdp} with the exponential kernel centered at $p = 0$ and adds analytic EDMD.
The vector field, $\sigma = 0.5$, $m = 16$, the sampling region, and the random seed are the same as in \Cref{fig:vdp}.
Since $\deg_k \partial = -1$ for this kernel, \Cref{cor:polynomial} guarantees exactness for $n = m + \deg F + \deg_k \partial = 18$, and we use $N = 380 = 2 r_n$ samples.
The Taylor coefficients and the Pad\'e approximants are computed as in \Cref{supp:pade}, except that the orthonormal basis for this kernel is \eqref{eq:supp_basis} without the Gaussian factor, so that the Taylor coefficients of the eigenfunction are directly $a_\alpha / (\sigma^{|\alpha|} \sqrt{\alpha!})$.
For analytic EDMD, the eigenvector is computed by a standard eigenvalue solver, as for EDMD.

The results are summarized in \Cref{tab:supp_vdp_exp}.
JetEDMD estimates the eigenvalue up to rounding errors, and the relative error of the Taylor coefficients of $|\psi|^2$ is about $2 \times 10^{-10}$.
Its Pad\'e approximant agrees with the one constructed from the exact Taylor coefficients, and the poles lie close to the limit cycle on $70$ of the $72$ rays.
The remaining error of the pole positions, $4.0 \times 10^{-3}$ in the median, is that of Pad\'e approximation itself and not of the estimation.
With the exponential kernel centered at $p$, EDMD is EDMD with monomial dictionaries.
Its eigenvalue error is about $10^{-4}$, but its Taylor coefficients are off by orders of magnitude, and part of the recovered limit cycle bends inward.
Analytic EDMD estimates the eigenvalue more accurately, with an error of about $8 \times 10^{-7}$, but the relative error of its Taylor coefficients is about $0.1$, and spurious poles appear inside the limit cycle.
We note that the Gram matrix of the kernel is numerically singular in this example, with a condition number of about $2 \times 10^{20}$, so that the result of analytic EDMD is also affected by rounding errors.
These results show that the accuracy of the eigenvalue does not imply that of the eigenfunction.
This figure also shows that the recovery of the singular set works with the exponential kernel, which is not translation invariant (\Cref{subsec:invariant_measure}).

\begin{table}[H]
    \centering
    \caption{Results of \Cref{fig:supp_vdp_exp}. The error of $|\psi|^2$ is computed for each degree as the largest error of the Taylor coefficients relative to the largest modulus of the exact coefficients, and the maximum over the degrees is shown. The pole errors are relative to the radius of the limit cycle.}
    \label{tab:supp_vdp_exp}
    \small
    \begin{tabular}{lcccc}
        \hline
        Method & Eigenvalue & Error of & Rays & Pole error \\
        & error & $|\psi|^2$ & without a pole & (median / max) \\
        \hline
        EDMD & $1 \times 10^{-4}$ & $1 \times 10^{1}$ & $6$ & $2.4 \times 10^{-2}$ / $0.52$ \\
        JetEDMD & $7 \times 10^{-15}$ & $2 \times 10^{-10}$ & $2$ & $4.0 \times 10^{-3}$ / $8.5 \times 10^{-3}$ \\
        Analytic EDMD & $8 \times 10^{-7}$ & $0.1$ & $6$ & $5.7 \times 10^{-2}$ / $0.58$ \\
        \hline
    \end{tabular}
\end{table}

\end{document}